\documentclass[11pt]{amsart}
\usepackage[utf8]{inputenc}
\usepackage{amsmath}
\usepackage{amssymb}
\usepackage{amsthm}
\usepackage{etoolbox}
\usepackage{tikz}
\usepackage{mathrsfs}
\usepackage{mathtools}
\usepackage{bbm}
\usepackage{breqn}
\usepackage[draft=false]{hyperref}
\usepackage{cleveref}
\usepackage[shortlabels]{enumitem}
\usepackage[margin=1.25in]{geometry}
\usepackage{tcolorbox}
\usepackage[backend = biber, maxbibnames = 99]{biblatex}

\numberwithin{equation}{section}

\newtheorem{thm}{Theorem}[section]

\newtheorem{lem}[thm]{Lemma}
\newtheorem{prop}[thm]{Proposition}
\newtheorem{exam}[thm]{Example}
\newtheorem{defn}[thm]{Definition}

\newtheorem*{asm}{Assumptions}
\numberwithin{equation}{section}

\theoremstyle{definition}
\newtheorem*{rmk}{Remark}

\let\oldtocsection=\tocsection

\let\oldtocsubsection=\tocsubsection

\let\oldtocsubsubsection=\tocsubsubsection

\renewcommand{\tocsection}[2]{\hspace{0em}\oldtocsection{#1}{#2}}
\renewcommand{\tocsubsection}[2]{\hspace{2em}\oldtocsubsection{#1}{#2}}
\renewcommand{\tocsubsubsection}[2]{\hspace{3em}\oldtocsubsubsection{#1}{#2}}

\newcommand{\bigand}{\hspace{0.5cm}\text{and}\hspace{0.5cm}}

\newcommand{\ip}[2]{\left\langle #1, #2 \right\rangle}
\newcommand{\norm}[1]{\left\lVert#1\right\rVert}
\newcommand{\modu}[1]{\left\lvert #1 \right\rvert}
\newcommand{\paren}[1]{\left( #1 \right)}
\newcommand{\brac}[1]{\left[ #1 \right]}

\newcommand{\dt}{\hspace{0.5mm}dt}
\newcommand{\dx}{\hspace{0.5mm}dx}

\newcommand{\N}{\mathbb{N}}
\newcommand{\Z}{\mathbb{Z}}

\newcommand{\R}{\mathbb{R}}

\newcommand{\F}{\mathcal{F}}
\newcommand{\E}{\mathbb{E}}
\newcommand{\T}{\mathbb{T}}

\newcommand\restr[2]{{
		\left.\kern-\nulldelimiterspace 
		#1 
		\vphantom{\big|} 
		\right|_{#2} 
}}

\hypersetup{
	colorlinks = true,
	linkcolor = blue,
	urlcolor = cyan,
}
\begin{document}
	\title{Duality and Regularity for the Br\"odinger Problem}
    \author[L. Tangpi]{Ludovic Tangpi}
    \address{Department of Operations Research and Financial Engineering, Princeton University, NJ}
    \email{ludovic.tangpi@princeton.edu}

    \author[K. Wong]{Kevin Wong}
    \address{Department of Operations Research and Financial Engineering, Princeton University, NJ}
    \email{kw2135@princeton.edu}

    \author[K. Zhang]{Kaiwen Zhang}
    \address{Department of Operations Research and Financial Engineering, Princeton University, NJ}
    \email{kezhang@princeton.edu}

    \begin{abstract}
        We study the Br\"odinger problem on the torus \(\mathbb T^d\), which seeks the path law closest in relative entropy to a reference diffusion subject to a prescribed marginal at every time. Using the stochastic control formulation and passing to the limit in finite-marginal Schrödinger bridges, we identify the optimal control as the spatial gradient of a scalar function \(u\), also known as the (optimal) potential. For smooth, strictly positive marginal densities and a reference drift \(b\in H^1_tH^s_x\) with \(s>(d+1)/2\), the Fokker-Planck equation yields a time-dependent elliptic equation from which we obtain \(u\in H^1_tH^{s+1}_x\). A Sobolev-It\^o formula then gives strong duality, explicit dual maximizers, and a representation of the optimal log-density as the sum of two endpoint terms and a time integral along the path. Using the same regularity, we prove that imposing the marginal constraints on a uniform grid with \(n\) intervals gives an \(O(n^{-\min(s,2)})\) bound for both the optimal-value gap and the mean-square control error under the continuous optimal law.
    \end{abstract}

    \maketitle 
    \tableofcontents

\section{Introduction}
Marginal-constrained stochastic transport problems have recently gained prominence due to their applicability to generative AI \cites{BMH26}{BTH21}{MTX25}{MTXY26}. The classical Schr\"odinger bridge problem provides a method to construct a stochastic interpolation between a prior and target distribution, making it aptly suited for creating static images, but not for applications that specify intermediate conditions, such as video generation. We extend this framework by considering the \textit{Br\"odinger or continuous Schr\"odinger bridge problem} by prescribing the marginal distribution at every time and seeking the path law closest in relative entropy to a given reference diffusion. Even with two marginals, iterative solvers can be costly in high dimensions. Furthermore, adding marginal constraints shrinks the feasible set. Fortunately, because these transport problems are intimately linked with stochastic control, we can leverage this connection to characterize the optimizer of the continuously constrained problem and derive convergence rates for the approximation obtained by enforcing the marginal constraints on a finite time grid.

\subsection{Precise formulation}
To be explicit, fix $d \in \N$ and consider the canonical space $\Omega = C([0,1], \T^d)$ with canonical process $X_t(\omega) = \omega(t)$. Equip $\Omega$ with its Borel $\sigma$-algebra and the canonical filtration $\F_t := \sigma(X_s : s \in [0,t])$. We will abuse notation and also use $\F_t$ to denote its completion under $R$ given below.

Let $\mu_0$ be a given initial distribution on $\T^d$, $b: [0,1] \times \T^d \to \T^d$ be the drift, and $R$ a probability measure on $\Omega$ such that $X_t$ has dynamics
\begin{align*}
    dX_t = b(t,X_t) \dt + dW_t, \quad X_0 \sim \mu_0
\end{align*}
where $W$ is an $R$-Brownian motion. Observe that $R$ is a Markov measure. We will call $R$ the \textit{reference measure}. This has generator
\begin{align*}
    L_t u := b(t,x) \cdot \nabla u(t,x) + \frac{1}{2}\Delta u(t,x)
\end{align*}
for $u \in \mathrm{dom}(L_t)$. For a path law $Q$, we will often write the time $t$ marginal of $X$ under $Q$ as $Q_t = Q \circ X_t^{-1}$.

We consider the following: 
\begin{defn}
    Let $t \mapsto \mu_t$ be a weakly continuous flow of probability measures on $\T^d$ and $R$ a reference path law. The Br\"odinger problem\footnote[2]{In the literature, this is also called the extended or continuous Schr\"odinger problem \cites{BL20}{M21}{BF20}.} is the minimization problem
    \begin{align}
        V(\mu) = \inf_Q \{\mathcal H(Q \mid R) : Q \circ X_t^{-1} = \mu_t, \, t \in [0,1]\} \label{Bro}
    \end{align}
    where the infimum is taken over path laws $Q$ and our convention is $\inf \emptyset = \infty$.
\end{defn}
The relative entropy\footnote[3]{In particular, $Q \mapsto \mathcal H(Q \mid R)$ is convex and lower semicontinuous. The feasible set is weakly closed, so standard convex analytic arguments ensure \eqref{Bro} is well-defined.} $\mathcal H$ is defined as 
\begin{align*}
	\mathcal H(Q \mid R) := \begin{cases}
		\E^R\brac{\frac{dQ}{dR} \log \frac{dQ}{dR}}, & Q \ll R \\
		\infty, & \text{else}
	\end{cases}.
\end{align*}
When $R$ is the law of a diffusion, it has been known since F\"ollmer's work \cite{Fo88} (see also \cites{L12}{M21}) that the relative entropy can be written as a quadratic control cost:
\begin{align*}
    \mathcal H(Q \mid R) = \mathcal H(Q_0 \mid R_0) + \E^Q\brac{\frac{1}{2} \int_0^1 \modu{\alpha_t}^2 \dt}
\end{align*}
where $\alpha_t$ is an $\F$-progressively measurable, square-integrable process. The optimal control also gives a representation of the optimal path-space density. With the reference started at $R_0 = \mu_0$, by Girsanov's theorem,
\begin{align}
    \frac{dQ}{dR} = 1_{\{dQ/dR > 0\}}\frac{dQ_0}{dR_0}(X_0) \mathcal E\paren{\int_0^\cdot \alpha_t \,dW_t}_1 \label{density}
\end{align}
where $\mathcal E$ is the stochastic exponential (see Section~\ref{sec:1.4}). Under $Q$, $X_t$ has new dynamics
\begin{align*}
    dX_t = (b(t,X_t) + \alpha_t) \dt + dW_t^Q
\end{align*}
where $W^Q$ is a $Q$-Brownian motion. Therefore, minimizing relative entropy equivalently amounts to minimizing the quadratic cost:
\begin{align*}
    V(\mu) = \inf_\alpha \left\{\E^Q\brac{\frac{1}{2} \int_0^1 \modu{\alpha_t}^2 \dt} : Q \circ X_t^{-1} = \mu_t, \, t \in [0,1]\right\}
\end{align*}
where the infimum is taken over $\F$-progressively measurable, square-integrable processes. In view of \eqref{density}, we will often associate a path law $Q$ with its control $\alpha$ and write $Q^\alpha$.

\begin{rmk}
    In \eqref{density}, the initial condition term $\mathcal{H}(Q_0 \mid R_0)$ becomes irrelevant when optimizing over admissible $Q$. Indeed, for feasible $Q$, $\mathcal H(\mu_0 \mid R_0)$ can be moved out of the infimum without impacting the minimization problem. So, we will, without loss of generality, take $Q_0 = R_0$. Similarly, we can take $R_0 = \mu_0$ to eliminate the coefficient of the stochastic exponential. Indeed, as $R$ is a Markov measure, we can reset the initial distribution at no additional cost. 
\end{rmk}

It is also known that the optimal control is Markovian and of gradient form:
\begin{align*}
    \alpha_t = \nabla u(t,X_t) \quad Q\otimes dt\text{-a.e.}
\end{align*}
for some measurable function $u: [0,1] \times \T^d \to \R$. See for instance Mikami \cite{M90}. As such, for $\alpha$ solving \eqref{Bro}, it is natural to center our analysis around the scalar potential $u$. In our setting, the prescribed marginals and the reference drift determine $u$, up to an additive function of time, through a weighted elliptic equation. The spatial and temporal regularity of $u$ allows us to construct dual maximizers explicitly and to quantify how spatial regularity improves the approximation obtained by imposing the marginal constraints on finer time grids. In particular, the bounds for the value gap and control error improve with the spatial Sobolev exponent, up to quadratic order in the mesh size. This provides a direct link between the optimizer's smoothness (which stems from the reference model) and the convergence of the approximation.

\subsection{Related literature}
Our formulation was studied in the context of large deviations by Cattiaux and L\'eonard \cite{CL94} for empirical distributions of independent copies of a diffusion, where they try to identify the rate function through this entropic minimization. In a series of papers \cites{M90}{M06}{Mi21}, Mikami observed this formulation allows one to construct semimartingales whose time-$t$ marginals solve the Fokker-Planck equation, known as \textit{Nelson's problem} in the literature \cite{DG87}. Mikami recovers \eqref{Bro} with both a quadratic cost \cite{M90} and general convex costs \cite{M06} as limits of discrete problems where the constraints only hold for a finite set of sampled times. In the quadratic case with marginal densities locally bounded away from zero, Mikami was able to show the optimal control admits a gradient form for a potential $u(t) \in H^1_{loc}(\R^d)$ for almost every $t$. In \cite{M06}, the Markovian form of the control was expanded to hold for general convex costs. In \cite{Mi21}, Mikami treats the full marginal flow directly by duality methods and recovers the optimal drift from a maximizing sequence for the continuous dual. In the quadratic case, the duality gap gives strong $L^2$ convergence of the corresponding gradients \cite[Theorem 4]{Mi21}, but leaves open both dual attainment and whether this limit is the gradient of a scalar function. More recently, Yao-Kim-Schiebinger \cite{YKS25}, through a small-time comparison to Brownian motion, were able to prove a first-order mesh bound for the relative entropy when the prescribed marginals come from a diffusion with a $C^{2,4}$ potential. We remark that our approach differs from \cite{YKS25} because their marginals come from their optimal diffusion, which have the assumed drift regularity. In contrast, we place no \textit{a priori} regularity assumptions on the optimal control but derive it from the reference process, which is separate from the optimal controlled process.

Another route to \eqref{Bro} comes from the study of incompressible fluids. This dates back to Arnold's variational formulation of the incompressible Euler equations by finding a geodesic on volume-and-orientation-preserving diffeomorphisms of the fluid domain subject to a fixed endpoint constraint \cite{A66}. This was relaxed probabilistically by Brenier in \cite{B89} into the problem of minimizing an averaged kinetic energy. More recently, Arnaudon et al. \cite{ACLZ20} extended Brenier's approach to the viscous case (i.e., Navier-Stokes) and realized an equivalent formulation in terms of relative entropy against the law of a reversible Brownian motion $R$. That is, for a joint endpoint law $Q_{01} = Q \circ (X_0, X_1)^{-1}$, they solve
\begin{align*}
    \inf_Q \{\mathcal H(Q \mid R) : Q \circ X_t^{-1} = \mathrm{vol} \;\text{for } t \in [0,1], \; Q_{01} = \pi \} 
\end{align*}
where $\mathrm{vol}$ is the volume measure and $\pi$ is a prescribed coupling of $\mathrm{vol}$ with itself. As in Brenier's formulation, the pressure field corresponding to the fluid's velocity becomes the Lagrange multiplier for the incompressibility constraint. We emphasize that imposing a joint endpoint condition greatly changes the problem. For example, it can be shown that the optimal $Q$ can fail to be Markovian, even when the reference $R$ is Markovian \cites{BL20}. 

To further illuminate the relevance of duality, Baradat and L\'eonard \cite{BL20} show the optimal log-density is an additive functional $A$ possibly depending on the path of the state process,
\begin{align*}
    Q = \exp(A(X_{[0,1]}))R.
\end{align*}
This raises the question, as done in both \cites{BL20}{ACLZ20}, of whether the functional can be represented by an ordinary time integral of some potential $F$:
\begin{align}
    A(X_{[0,1]}) = \int_0^1 F(t,X_t) \dt. \label{add_func}
\end{align}
Indeed, in this case, the potential $F$ is also the Lagrange multiplier for the marginal constraints and hence a dual maximizer. In the Navier-Stokes interpretation \cite{ACLZ20} (i.e., with a joint endpoint), $F$ recovers the scalar pressure associated with the fluid's velocity; however, existence of $F$ and the representation \eqref{add_func} necessitated dual attainment by bounded functions. In a subsequent paper, Baradat \cite{B20} used variational arguments to establish the existence in the space of distributions. When the joint endpoint constraint is not present, \eqref{add_func} has not been obtained to the best of the authors' knowledge. 


Using Fenchel duality to write \eqref{Bro} as a maximization problem naturally causes $F$ to appear as the multiplier, so duality provides a natural route to show existence and regularity of $F$. Moreover, many different formulations of the dual problem have been shown to enjoy strong duality. L\'eonard \cite{L01} derived dual problems for a variety of convex integral functionals using general duality theory. Backhoff-Veraguas and Fontbona \cite{BF20} treat strictly convex and differentiable costs and show dual attainment as the limit of gradient fields of test functions under an Orlicz-type norm. However, determining whether the maximizing field in the Orlicz closure admits a gradient representation is a separate step.

Lastly, we address the quantitative link between regularity and convergence to the continuous problem. This improvement in convergence rates due to regularity has recently gained traction in the computational literature for the entropic optimal transport problem\footnote[1]{This is actually equivalent to the static version of the two-marginal problem \eqref{SBP} defined in Section~\ref{sec:3} \cites{N21}{L14}.}. For instance, Pooladian and Niles-Weed \cite{PNW21}, in estimating transport maps, show that greater smoothness of the conjugate potential improves the squared $L^2$ approximation rate for the target optimal map by passing through duality principles, whereby further motivating the joint study of duality and regularity. More geometrically, Chiarini et al. \cite{CCGT25} provide new sufficient conditions for exponential convergence of Sinkhorn's algorithm as a result of semiconcavity propagation. Indeed, they show the rate depends linearly on the regularization. 


\subsection{Layout} The organization of the paper is as follows. We finish this section by collecting notation. Section~\ref{sec:2} will state our precise assumptions and present our main results in Theorems~\ref{thm:2.1} and \ref{thm:2.2}. In Section~\ref{sec:3}, we review the necessary classical results for finite-marginal problems. In particular, we give a new proof for the gradient form of the Br\"odinger control through approximation arguments. With the optimal potential, Section~\ref{sec:4} gives the proofs of our results.

\subsection{Notation} \label{sec:1.4} Here, we will gather our notational conventions. We write $\modu{\cdot}$ to denote the Euclidean norm or the Lebesgue measure of a set. Unlabeled integrals will always be taken to be over the whole domain $\T^d$ against the Lebesgue measure unless noted otherwise. For any positive quantity $B$, we write $A \lesssim B$ to mean the existence of a (positive) constant $C$ such that $A \leq CB$. If $C$ depends on a separate parameter $\alpha$, we will write $A \lesssim_\alpha B$ to mean $A \leq C_\alpha B$. The value of $C$ can change from line to line. If $A \lesssim B$ and $B \lesssim A$, we will write $A \sim B$. Note that the constants in the inequalities could be different. 

For a function $u(t,x)$, we will use $\nabla u$ to denote the gradient vector in $x$ and $\partial_t u$ to denote derivatives in $t$. For second order, $\Delta u = \sum_i \partial_i \partial_i u$ will be the spatial Laplacian and $\nabla^2 u = (\partial_i \partial_j u)_{ij}$ will denote the $d\times d$ Hessian matrix.

For a (continuous) semimartingale $Y$, we write its stochastic exponential
\begin{align*}
    \mathcal E(Y)_t := \exp\paren{Y_t - \frac{1}{2}\langle Y\rangle_t},
\end{align*}
where $\langle Y \rangle_t$ denotes the quadratic variation process. If $Q$ is a probability measure on a measurable space $(\Omega, \F)$, then $\E^Q$ denotes expectation with respect to $Q$. If $Q$ has a control $\alpha$, then we will write $Q^\alpha$ to be the corresponding law. If $X_t$ is a stochastic process taking values in $\T^d$, then we will write $Q_t := Q \circ X_t^{-1}$ to denote its marginal at time $t$ on $\T^d$ under $Q$. For $s,t \in [0,1]$, $Q_{st} = Q \circ (X_s, X_t)^{-1}$ will denote the joint law. 

Let $\mathcal P(\T^d)$ be the set of Borel probability measures on $\T^d$, endowed with the weak topology. We will always use $dx$ to denote the standard Lebesgue measure. In particular, we normalize $\lvert \T^d \rvert =1$. Let $W^{k,p}$ be the standard Sobolev space of $k$-weakly differentiable functions whose derivatives all have finite $L^p$-norm. When $p=2$, we write $W^{k,2} = H^k$. We will always understand $L^p$ and $W^{k,p}$ with respect to the Lebesgue measure unless specified otherwise. For Bochner spaces, we use subscripts to distinguish membership in time and space. For example, $u \in H^1_t H^s_x$ means $u$ is $H^1$ in time and $H^s$ in space.

Lastly, for a measure $\mu$ and a $\mu$-integrable function $f$, we will use the pairing
\begin{align*}
    \ip{f}{\mu} = \int f \,d\mu.
\end{align*}

\section{Main results}
\label{sec:2}
Let us specify our assumptions and present our main results. 

\begin{asm}
	Unless otherwise noted, we will assume the following:
	\begin{enumerate}[({A}1)]
		\item The prescribed marginals satisfy $d\mu_t = p(t,x) \dx$, where $p \in C^\infty([0,1] \times \T^d)$ and $p > 0$.
		\item The value function for \eqref{Bro} is finite: $V(\mu) < \infty$.
		\item For any $0 \leq t_1 < t_2 \leq 1$, suppose
		\begin{align*}
            \mathcal H(\mu_{t_1} \otimes \mu_{t_2} \mid R_{t_1 t_2}) < \infty.
        \end{align*}
        \item The drift satisfies $b \in H^1([0,1], H^s(\T^d))$ for some $s > (d+1)/2$.
	\end{enumerate}
\end{asm}

\begin{rmk} \hfill
    \begin{enumerate}[(a)]
        \item As $s > d/2$, Sobolev embedding implies that $b$ is H\"older in both variables. In particular, $H^s(\T^d) \hookrightarrow C^{0,a}_b(\T^d)$ for any $a$ such that $s > d/2 + a$. Since $b$ is bounded, the SDE for $X$ admits a strong solution by a classical result of Veretennikov \cite{V81}. We note that this does not imply the drift is strongly differentiable.
        \item In much of the literature, such as \cites{L01}{L12}{L14}{BL20}, an important condition is that the reference Markov measure $R$ must also be \textit{irreducible}. That is, for all $0 \leq t_1 < t_2 \leq 1$,
        \begin{align*}
            R_{t_1} \otimes R_{t_2} \ll R_{t_1 t_2} \ll R_{t_1} \otimes R_{t_2}.
        \end{align*}
        Since the SDE is strongly solvable, we have $R_t \sim dx$ for all $t$. 
        \item Another consequence of (A1)--(A3) and boundedness of $b$ is that we have $\mu_t \sim dx \sim R_t$ for every $t > 0$. Hence, for any feasible $Q$, we have $Q_t \sim R_t$.
        \item The assumption (A2) is equivalent to the existence of a path law $Q$ with $Q_t = \mu_t$ for all $t$ and has finite relative entropy $\mathcal H(Q \mid R) < \infty$. Existence of such measures have been considered in \cites{DG87}{CL95}.
    \end{enumerate}
\end{rmk}

Our first main result is a statement on strong duality as a consequence of the regularity of the optimal potential. 

\begin{thm}\label{thm:2.1}
    Suppose (A1)--(A4) hold on $\T^d$. In particular, suppose $b \in H^1_t H^s_x$ for some $s > (d+1)/2$. Then we have strong duality for the Br\"odinger problem \eqref{Bro},
    \begin{multline}
        V(\mu) = \sup_{f_0, f_1, F} \Bigg\{\ip{f_0}{\mu_0} + \ip{f_1}{\mu_1} + \int_0^1 \int F(t,x) \,d\mu_t \dt \\
        -\log \E^R\brac{\exp\paren{f_0(X_0) + f_1(X_1) + \int_0^1 F(t,X_t) \dt}}\Bigg\} \label{strong_dual}
    \end{multline}
    where the supremum ranges over $f_0, f_1 \in H^{s+1}(\T^d), F\in L^2([0,1], H^{s-1}(\T^d))$, and there exists $u \in H^1([0,1], H^{s+1}(\T^d))$ with spatial mean zero such that the supremum is attained at
    \begin{align}
        f_0 = -u(0,\cdot), \quad f_1 = u(1,\cdot), \quad F = -\paren{\partial_t + L_t}u - \frac{1}{2}\modu{\nabla u}^2. \label{eqn:2.2}
    \end{align} 
    Moreover, if $Q$ is the optimal path law with control $\alpha$, then $u$ is the potential satisfying
    \begin{align}
        \alpha_t = \nabla u(t,X_t), \quad Q\otimes\,dt\text{-a.e.}
    \end{align}
    and the optimal log density admits the form
    \begin{align*}
        \log \frac{dQ}{dR} = u(1,X_1) - u(0,X_0) + \int_0^1 F(t,X_t) \dt \quad R\text{-a.s.}
    \end{align*}
\end{thm}

The proof of Theorem~\ref{thm:2.1} will be split between Sections~\ref{sec:3} and \ref{sec:4}; here, the results are gathered for ease of presentation. The argument proceeds as follows. In Section~\ref{sec:3}, we first show that the optimal control for \eqref{Bro} can be realized as the gradient of a scalar potential $u$ by taking discrete-time approximations of the full continuous problem. That is, for a partition $\Pi_n$ of $[0,1]$, the \textit{multi-marginal Schr\"odinger bridge problem} is
    \begin{align}
        V^n(\mu) = \inf_Q \{\mathcal H(Q \mid R) : Q \circ X_{t_i^n}^{-1} = \mu_{t_i^n}, \, i = 0,1,\ldots, n\} \label{mmSBP}
    \end{align}
where $t_i^n \in \Pi_n$. As in \cites{BF20}{M06}, the marginal flow gives an elliptic equation at each time for $u$, so elliptic estimates and a time differentiability argument give quantitative control on the $H^1_t H^{s+1}_x$-norm of $u$ purely from the marginals and drift. Leveraging both the duality approach from \cite{CL94} and the limiting arguments from \cite{M06}, we put forth the dual formulation \eqref{strong_dual} of the quadratic Br\"odinger problem and prove dual attainment. The regularity lets us apply It\^o's formula to construct the dual maximizers \eqref{eqn:2.2} explicitly and to represent the optimal log-density as two endpoint terms and an ordinary time integral. In particular, we do not need to place any \textit{a priori} structural assumptions on the path density. 

The same regularity from above controls the approximation error. On each subinterval $[t_{i-1}^n, t_i^n]$, we compare $u$ with the solution of the unforced Hamilton-Jacobi-Bellman (HJB) equation. Time regularity controls the change in $u$ across the interval, while spatial regularity controls the short-time semigroup error. On a uniform grid with $n$ intervals, this yields a superlinear rate for both the optimal-value gap and the squared $L^2$ control error.

\begin{thm} \label{thm:2.2}
    Under the hypotheses of Theorem~\ref{thm:2.1}, let $Q$ and $\alpha$ be the optimal law and control for \eqref{Bro}. On a uniform partition $\Pi_n$ with mesh size $\norm{\Pi_n} = 1/n$, let $Q^n$ be the multi-marginal optimal law for \eqref{mmSBP} with control $\alpha^n$ satisfying $Q^n = Q^{\alpha^n}$. Then,
    \begin{align*}
        V(\mu) - V^n(\mu) = \frac{1}{2}\norm{\alpha - \alpha^n}_{L^2(Q\otimes \dt)}^2 = O(n^{-\min(s,2)})
    \end{align*}
    where the implicit constant depends only on $s, \norm{p}_{L^\infty_{t,x}}, \norm{b}_{L^\infty_tH^s_x}, \norm{u}_{H^1_t H^{s+1}_x}$.
\end{thm}

We emphasize again the importance of the regularity of $b$ (and subsequently $u$). In Theorem~\ref{thm:2.1}, we can bootstrap additional derivatives on $u$ and the dual maximizers provided $b$ supports higher regularity. Indeed, if $b$ is smooth, then we can take the potential and dual class also to be pointwise smooth.

\begin{rmk}
    On $\T^d$, (A2) and (A3) follow from (A1) and (A4), so it is not strictly necessary to assume these. However, in a forthcoming work, we will generalize Theorems~\ref{thm:2.1} and \ref{thm:2.2} to $\R^d$, where (A2) and (A3) do not immediately extend. 
\end{rmk}

\section{Results on finite-marginal problems}
\label{sec:3}
Requiring the constraints to hold for every $t \in [0,1]$ in \eqref{Bro} can be infeasible, so a natural relaxation is to sample the marginal flow $\mu_t$ at finitely many times and require the diffusion to satisfy the conditions only at discrete times. 

\subsection{Two marginals} Prescribing only the initial and terminal marginals in \eqref{mmSBP} recovers the \textit{classical Schr\"odinger bridge}:
\begin{align}
	V(\mu_0, \mu_1) = V^2(\mu) = \inf_Q \left\{\mathcal H(Q \mid R): Q \circ X_0^{-1} = \mu_0, \, Q \circ X_1^{-1} = \mu_1 \right\}. \label{SBP}
\end{align}
These results are mostly from \cites{L12}{L14}{N21} and we refer the reader there for proofs. 
\begin{prop}[\cites{N21}{L01}{L14}]
    There exist finite measurable functions $\varphi, \psi$, called (Schr\"odinger) potentials, such that the unique minimizer $Q^\ast$ of \eqref{SBP} satisfies
    \begin{align}
        \frac{dQ^\ast}{dR} = e^{\varphi(X_0) + \psi(X_1)} \quad R\text{-a.s.} \label{2.4}
    \end{align}
    These potentials are unique up to zero-sum constant shifts. 

    Define the dual problem:
    \begin{align*}
        D(\mu_0, \mu_1) = \sup_{\varphi, \psi} \int_{\T^d} \varphi \,d\mu_0 + \int_{\T^d} \psi \,d\mu_1 - \log \E^R\brac{e^{\varphi(X_0) + \psi(X_1)}}
    \end{align*}
    where $\varphi \in L^1(\mu_0), \psi \in L^1(\mu_1)$. Then $D(\mu_0, \mu_1) = V(\mu_0, \mu_1)$.      

    If, in addition,
    \begin{align*}
        \mathcal H(\mu_0 \otimes \mu_1 \mid R_{01}) < \infty,
    \end{align*}
    then the potentials $(\varphi, \psi)$ in \eqref{2.4} are integrable and attain the dual.
\end{prop}

We take a large dual class above because it allows for dual attainment; however, the value $D$ is unchanged if the class is restricted to $C_b(\T^d)$, continuous and bounded functions, or $B_b(\T^d)$, Borel measurable and bounded.

Let us propagate the terminal potential $\psi$ in time and consider
\begin{align*}
    u(t,x) := \log \E^R[e^{\psi(X_1)} \mid X_t = x].
\end{align*}
Then $u$ solves the HJB equation with terminal condition $\psi$:
\begin{align*}
    \begin{cases}
        (\partial_t + L_t) u + \frac{1}{2}\modu{\nabla u}^2 = 0 \\
        u(1,x) = \psi(x)
    \end{cases},
\end{align*}
where this holds pointwise since $u$ is sufficiently regular by parabolic smoothing, see \cite[Proposition 2.1]{DP91}. There is also a corresponding HJB system with initial condition $\varphi$, but we will not need it, see \cite{L14}.

In particular, $\nabla u$ is classically defined, so the measure $Q$ given by density
\begin{align*}
    \frac{dQ}{dR} = \mathcal E\paren{\int_0^\cdot \nabla u(t,X_t) \,dW_t}_1 
\end{align*}
solves the classical Schr\"odinger bridge problem \eqref{SBP}.

\subsection{Multiple marginals} Many of the above results readily extend to the case when one has $n$ constraints. See \cites{BL20}{L01}{CL20}{M21}{Mi21}.

Let us remark that we will often suppress the dependence on $n$ in $t_i^n$ and $\mu_{t_i^n}$ to prevent notation from becoming cumbersome. In the multi-marginal case, one should think of each $\mu_{t_i}$ as coming from a flow $\mu_t$ since the goal is to send $n \to \infty$. Thus, for short, we will write $V^n(\mu)$ to mean a finite set $\{\mu_{t_i} : i = 0,1, \ldots, n\}$. As in \eqref{Bro}, we can rewrite the entropy as a quadratic control cost in $\alpha^n$.

The multi-marginal problem \eqref{mmSBP} has been studied in its own right. Baradat and L\'eonard \cite{BL20} prove a decomposition of the functional
\begin{align*}
    A(X_{[0,1]}) = \sum_{i=0}^n f_i(X_{t_i})
\end{align*}
into measurable functions $f_i$ under only irreducibility of the Markov measure $R$, but then focus on incorporating a joint endpoint constraint than on duality. We also mention \cite{M21}, who proved the integrability of $f_i$ in the static case for decaying marginals, and their regularity when the reference is a Langevin diffusion. 

\begin{prop}[{\cites{L01}{BL20}{M21}}]\label{prop:mmSBP_results}
    There exist finite measurable functions $\varphi_0, \ldots, \varphi_n$ such that the unique minimizer $Q^n$ of \eqref{mmSBP} satisfies 
    \begin{align*}
        \frac{dQ^n}{dR} = \exp\left(\sum_{i=0}^n \varphi_i(X_{t_i})\right) \quad R\text{-a.s.}
    \end{align*}
    These potentials are unique up to constant shifts $\varphi_i \mapsto \varphi_i + c_i$ with $\sum_i c_i = 0$. 

    Define the dual problem:
    \begin{align*}
        D^n(\mu) = \sup_{\varphi_0,\ldots,\varphi_n} \sum_{i=0}^n \int \varphi_i \,d\mu_{t_i} - \log \E^R\brac{\exp\paren{\sum_{i=0}^n \varphi_i(X_{t_i})}}
    \end{align*}
    where $\varphi_i \in L^1(\mu_{t_i})$. Then $D^n(\mu) = V^n(\mu)$. 
    
    If, in addition,
    \[
        \mathcal H\left(
            \bigotimes_{i=0}^{n}\mu_{t_i}
            \,\middle|\, R_\Pi
        \right)<\infty, \quad R_\Pi := R \circ (X_{t_0}, \ldots, X_{t_n})^{-1}
    \]
    then the potentials are integrable and attain the dual.
\end{prop}

Other formulations of the dual can be found in \cites{DMG20}{M21} and also enjoy strong duality. However, when working on $\R^d$, dual attainment is not clear -- in both Propositions 3.1 and 3.2 -- which is why we need (A3). Existence of $(\varphi, \psi)$ factoring the optimal density is not hard to achieve, but connecting them to the dual problems and showing that they maximize the dual objective is a more stringent condition. Indeed, it is not clear the potentials are separately integrable without a condition like (A3). See \cite[Lemma 2.21]{N21} or \cite[Section 2.6]{L14}.

Since we can solve the multi-marginal for each partition $\Pi_n$ of $[0,1]$, by sending the mesh size to 0, we recover the continuous case. We will also give a self-contained proof for our setting, but also refer to \cite[Theorem 3.15]{M21} and \cites{M90}{M06}. It is not necessary to require the partitions to be nested by weak continuity of $t \mapsto \mu_t$, but for expositional purposes, we will do so for the remainder of the paper.

\begin{prop} \label{prop:converge}
	Let $t \mapsto \mu_t$ be a continuous flow of probability measures on $\T^d$ and $\{\Pi_n\}_n$ be a sequence of increasing partitions of $[0,1]$ with mesh size vanishing
    \begin{align*}
        \norm{\Pi_n} = \max_i \modu{t_i - t_{i-1}} \to 0.
    \end{align*}
    For each $n$, let $V^n(\mu)$ be the multi-marginal problem from \eqref{mmSBP}. If (A2) holds, then $V(\mu)$ and $V^n(\mu)$ admit unique minimizers $Q^\ast$ and $Q^n$ respectively. Moreover $Q^n \rightharpoonup Q^\ast$ and $\mathcal H(Q^n \mid R) \to \mathcal H(Q^\ast \mid R)$. Consequently, $V^n(\mu) \to V(\mu)$.
\end{prop}

\begin{proof}
    Let $\mathcal P(\mu)$ be the feasible set for $V(\mu)$; that is,
    \begin{align*}
        \mathcal P(\mu) := \{Q \in \mathcal P(\Omega) : Q \circ X_t^{-1} = \mu_t, \, t \in [0,1]\}
    \end{align*}
    and $\mathcal P^n(\mu)$ the feasible set for $V^n(\mu)$:
    \begin{align*}
        \mathcal P^n(\mu) := \{Q \in \mathcal P(\Omega): Q \circ X_{t_i^n}^{-1} = \mu_{t_i^n}, \, i = 0, \ldots, n\}.
    \end{align*}
    As $\Pi_n \subseteq \Pi_{n+1}$, $\mathcal P^n(\mu)$ decreases to $\mathcal P(\mu)$ and so 
    \begin{align*}
        \bigcap_{n \ge 1} \mathcal P^n(\mu) = \mathcal P(\mu)
    \end{align*}
    where we use weak continuity of $\mu_t$ to take limits. 

    Observe that this also implies $V^n(\mu) \leq V^{n+1}(\mu) \leq V(\mu)$, so $(V^n(\mu))_n$ is non-decreasing and bounded above. Thus, this converges to some $V^* \leq V(\mu)$. Since the level sets
	\begin{align*}
		\{Q : \mathcal H(Q \mid R) \leq V^*\}
	\end{align*}
	are weakly compact in $\mathcal P(\Omega)$, if $Q^n$ minimizes $V^n(\mu)$, then $\{Q^n\}_n$ admits a weakly convergent subsequence (not relabeled) $Q^n \rightharpoonup Q^*$. 

    Fix $m$. Then for all $n$ sufficiently large, $Q^n \in \mathcal P^m(\mu)$. As $\mathcal P^m(\mu)$ is weakly closed, $Q^\ast \in \mathcal P^m(\mu)$. Since $m$ was arbitrary, $Q^\ast \in \bigcap_m \mathcal P^m(\mu) = \mathcal P(\mu)$ and hence feasible for $V(\mu)$ with $V(\mu) \leq \mathcal H(Q^\ast \mid R)$. Lower semicontinuity of $\mathcal H$ gives
	\begin{align*}
		\mathcal H(Q^\ast \mid R) \leq \liminf_{n \to \infty} \mathcal H(Q^n \mid R) \leq \liminf_{n \to \infty} V^n(\mu) = V^*.
	\end{align*}
	Putting everything together, we have
	\begin{align*}
		V^* = V(\mu) = \mathcal H(Q^* \mid R)
	\end{align*}
	so $Q^*$ is the unique minimizer of $V$, by strict convexity of $\mathcal H(\cdot \mid R)$. Hence, every convergent subsequence of $Q^n$ converges weakly to $Q^*$ and thus the entire sequence does as well.
\end{proof}

\subsection{Approximation of the continuous problem} By the convergence result from the previous proposition, we expect many of the results from the two-marginal case to apply in the multi-marginal case, and subsequently limit to the continuous case. In this part, we will confirm many of the above properties do extend through the limit. Many of the results are extensions of what is known in the literature, but we could not find explicit references for our desired versions, so we will provide proofs for completeness. 

For each $t \in [t_{i-1}, t_i)$, define the backward potential:
\begin{align*}
    \phi^n(t,x) = \E^R\brac{\prod_{k=i}^n f_k(X_{t_k}) \;\middle|\; X_t = x}
\end{align*}
where $f_i = e^{\varphi_i}$ factor the optimal density
\begin{align*}
    \frac{dQ^n}{dR} = \prod_{i=0}^n f_i(X_{t_i}).
\end{align*}
By the Markov property and since $dQ^n/dR$ has unit expectation, $\phi^n < \infty$ a.e.

\begin{prop}[Jump HJB] \label{prop:jump_HJB}
    Let $u^n := \log \phi^n$ and $L_t$ be the generator for $R$. Then $u^n$ (strongly) solves the jump HJB
    \begin{align}
        (\partial_t + L_t)u^n + \frac{1}{2}\lvert \nabla u^n \rvert^2 &= 0, \quad t \in (t_{i-1}, t_i) \label{HJB} \\
        \lim_{t \uparrow t_i} u^n(t,x) - u^n(t_i, x) &= \log f_i, \\
        u^n(1, \cdot) &= \log f_n 
    \end{align}
    Moreover, if $Q^n$ is the optimal law for the multi-marginal problem, its control is of gradient form:
    \begin{align*}
        \alpha^n_t = \nabla u^n(t,X_t) = \nabla \log \phi^n(t,X_t) \quad Q^n \otimes \dt\text{-a.e.}
    \end{align*}
\end{prop}

\begin{proof}
    For each $i$, write 
    \begin{align*}
        g_i(x) := f_i(x) \phi^n(t_i, x)
    \end{align*}
    and $g_n = f_n$ when $i = n$. For $t \in (t_{i-1}, t_i)$ and any $x$, the Markov and tower properties give
    \begin{align*}
        e^{u^n(t,x)} = \phi^n(t,x) = \E^R\brac{g_i(X_{t_i}) \mid X_t = x}.
    \end{align*}
    By \cite[Proposition 2.1]{DP91}, H\"older continuity of $b$ implies existence of a $C^{1,2}$ solution to 
    \begin{align*}
        \begin{cases}
            (\partial_t + L_t)\varphi = 0, & t \in [t_{i-1}, t_i) \\
            \varphi(t_i, x) = g_i(x)
        \end{cases}.
    \end{align*}
    By It\^o's formula, for any $s \in [t, t_{i})$, 
    \begin{align*}
        \varphi(t,X_t) = \E^R\brac{\varphi(s,X_s) \mid \F_t}.
    \end{align*}
    As $s \to t_i$, the terminal-value problem gives that 
    \begin{align*}
        \varphi(t,X_t) = \E^R\brac{g_i(X_{t_i}) \mid \F_t} = e^{u^n(t,X_t)}
    \end{align*}
    where we use the Markov property again. Thus, on each subinterval $(t_{i-1}, t_i)$, $u^n$ admits a $C^{1,2}$ representation and solves \eqref{HJB}. 
    
    For the jump terms, recall by our convention, as $t \uparrow t_i$,
    \begin{align*}
        \lim_{t \uparrow t_i} \phi^n(t,x) = f_i(x) \phi^n(t_i, x) 
    \end{align*}
    where 
    \begin{align*}
        \phi^n(t_i, x) = \E^R\brac{\prod_{k=i+1}^n f_k(X_{t_k}) \;\middle|\; X_{t_i} = x}.
    \end{align*}
    Taking logs gives the jump terms. 

    To show the control is Markovian, if $t \in (t_{i-1}, t_i)$, the Markov property again applies 
    \begin{align*}
        Z_t := \E^R\brac{\frac{dQ^n}{dR} \;\middle|\; \F_t} = \paren{\prod_{j < i} f_j(X_{t_j})} \E^R\brac{\prod_{j=i}^{n} f_j (X_{t_j}) \;\middle|\; X_t} =: A_i \phi^n(t,X_t)
     \end{align*}
    where we write $A_i := \prod_{j <i} f_j(X_{t_j})$. For such a $t > t_{i-1}$, $A_i$ is fixed, so
    \begin{align*}
       dZ_t = A_i d \phi^n(t,X_t) = A_i \nabla \phi^n \,dW_t = Z_t \nabla \log \phi^n \,dW_t
    \end{align*}
    where $d\phi(t,X_t) = \nabla \phi^n \,dW_t$ by the It\^o argument above. The interval was arbitrary, so this shows $Z_t$ has the form
    \begin{align*}
        Z_t = \mathcal E\paren{\int_0^\cdot \nabla \log \phi^n \,dW_t}_t.
    \end{align*} 
    By Girsanov's theorem, we have $\alpha^n_t = \nabla \log \phi^n(t,X_t)$ $Q^n \otimes dt$-a.e. 
\end{proof}

We remark that the jump HJB agrees with the HJB from \cite{ACLZ20}, but we do not need to assume any regularity in the potentials $f_i$. 

The natural idea to recover the continuous problem is to send $n \to \infty$ in \eqref{HJB} above and derive a limiting HJB. But this is difficult because $\varphi_i = \log f_i$ are only assumed to be integrable, and so the jump terms lack control. Indeed, $\log f_i$ should grow at most $O(\modu{t_i - t_{i-1}})$ with constant uniform in $n$ as the partitions become finer. It turns out, the Fokker-Planck equation is more suitable and allows us to leverage convergence of $u^n$. We can see this already as it was used to establish the Markovian form of the optimal control for \eqref{Bro}.

\begin{prop}[{\cite[Proposition 1(ii)]{Mi21}}] \label{prop:markov}
    Let $Q$ be the optimal law for $V(\mu)$ with control $\alpha$. Then, there exists a measurable function $a(t,x)$ such that $\alpha_t = a(t,X_t)$ $Q\otimes \dt$-a.e.
\end{prop}

The proof of this boils down to taking a projection
\begin{align*}
    a(t,x) := \E^Q[\alpha_t \mid X_t =x ]
\end{align*}
and showing it satisfies the (weak) Fokker-Planck equation
\begin{align}
	\partial_t \mu_t &= L_t^\ast \mu_t - \nabla \cdot (a(t,\cdot) \mu_t) = - \nabla \cdot [(b(t,\cdot) + a(t,\cdot))\mu_t] + \frac{1}{2}\Delta \mu_t. \label{FP}
\end{align}
where $L^*$ is the adjoint operator of $L$.

\begin{lem} \label{lem:abs_cont}
	For each $n$, let $Q^n$ be the optimizer for $V^n(\mu)$ and $Q$ the optimizer for $V(\mu)$. Then $Q \ll Q^n$.
\end{lem}
\begin{proof}
    By Proposition~\ref{prop:mmSBP_results}, the density of $Q^n$ is
    \begin{align*}
        \frac{dQ^n}{dR} = \exp\left(\sum_{i=0}^n \varphi_i(X_{t_i})\right) > 0, \quad R\text{-a.s.}
    \end{align*} 
    Hence $Q^n \sim R$. Finite entropy gives $Q \ll Q^n$.
\end{proof}

\begin{prop} \label{prop:3.7}
    Let $\{\Pi_n\}_n$ be a sequence of partitions with vanishing mesh. If (A3) holds, then
    \begin{align*}
		\E^Q\brac{\frac{1}{2} \int_0^1 \lvert \alpha_t - \alpha^n_t \rvert^2 \dt} = \mathcal H(Q \mid R) - \mathcal H(Q^n \mid R)
	\end{align*}
	for all $n$. In particular, $\alpha^n \to \alpha$ in $L^2(Q \otimes dt)$.
\end{prop}
\begin{proof}
    Under (A3), Proposition~\ref{prop:mmSBP_results} gives dual attainment for $V^n(\mu)$, so there exist  $\varphi_0, \ldots, \varphi_i$ such that 
		\begin{align*}
			\frac{dQ^n}{dR}= \exp\brac{\sum_i \varphi_i(X_{t_i})}.
		\end{align*}
		A straightforward computation gives
		\begin{align*}
			\E^Q\brac{\log \frac{dQ^n}{dR}} = \mathcal H(Q^n \mid R).
		\end{align*}
		By Lemma~\ref{lem:abs_cont}, since $Q \ll Q^n$ for each $n$, 
		\begin{align*}
			\log \frac{dQ}{dR} = \log \frac{dQ}{dQ^n} + \log \frac{dQ^n}{dR}
		\end{align*}
		and so
		\begin{align*}
			\mathcal H(Q \mid R) = \mathcal H(Q \mid Q^n) + \mathcal{H}(Q^n \mid R).
		\end{align*}
		Rearranging,
		\begin{align*}
			\mathcal H(Q \mid Q^n) = \mathcal H(Q \mid R) - \mathcal H(Q^n \mid R) \to 0
		\end{align*}
		where the convergence is by Proposition~\ref{prop:converge}. We can also write the LHS as 
		\begin{align*}
			\mathcal H(Q \mid Q^n) = \E^Q\brac{\frac{1}{2}\int_0^1 \lvert \alpha_t - \alpha_t^n \rvert^2 \dt}
		\end{align*}
		with an application of Girsanov. 
	\end{proof}

By characterizing the convergence of $\alpha^n$, we can give a different proof than \cite{M90} that $\alpha$ admits a gradient form. In particular, our limit is from the strong convergence of the normalized potentials; whereas in \cite{M90}, Mikami identifies the limiting field as the gradient of a distribution $G(t,\cdot)$. Then, he invokes a Sobolev result to represent $G(t,\cdot)$ by a function $\Phi(t,\cdot) \in H^1_{loc}(\R^d)$.

\begin{prop} \label{prop:3.10}
    Let $\alpha^n_t = \nabla \log \phi^n(t,X_t), \alpha_t = a(t,X_t)$, and $\alpha^n \to \alpha$ in $L^2(Q \otimes dt)$. Define 
    \begin{align*}
        m^n(t) = \int_{\T^d} \log \phi^n(t,x) \dx.
    \end{align*}
    Then, there exists $\phi > 0$ such that
    \begin{align*}
        \log \phi^n - m^n(t) \to \log \phi
    \end{align*}
    in $L^2_t H^1_{x}$ and $\alpha_t = \nabla \log \phi(t,X_t)$ $Q \otimes dt$-a.e.
\end{prop}
\begin{proof}
    As $p > 0$ and is continuous, $c := \min_{t,x} p(t,x) >0$. Let 
    \begin{align*}
        u_n(t,x) := \log \phi^n(t,x) - m^n(t)
    \end{align*}
    and observe that $u_n$ has zero spatial mean. Since $Q \ll Q^n$ by Lemma~\ref{lem:abs_cont}, $\alpha^n_t = \nabla \log \phi^n(t,X_t)$ holds $Q \otimes dt$-a.e. as well, so by the Poincar\'e inequality,
    \begin{align*}
        \int_0^1 \norm{u_n(t)}_{H^1_x}^2 \dt \lesssim \frac{1}{c}\int_0^1 \int \modu{\nabla u_n(t,x)}^2 \,d\mu_t \dt = \frac{1}{c} \int_0^1 \E^Q[\lvert \alpha_t^n \rvert^2] \dt 
    \end{align*}
    which is finite, so $u_n \in L^2_t H^1_x$. 
    
    By the same reasoning,
    \begin{align*}
        \int_0^1 \norm{u_n(t) - u_m(t)}_{H^1_x}^2 \dt \lesssim \E^Q\brac{\int_0^1 \modu{\alpha_t^n - \alpha_t^m}^2 \dt} \to 0
    \end{align*}
    so $\{u_n\}_n$ is Cauchy in $L^2_t H^1_{x}$. Thus, it converges to some $u$. As $\nabla u_n = \nabla \log \phi^n \to a$ in $L^2([0,1] \times \T^d)$, we have $a = \nabla u$ a.e. Writing $\phi := \exp(u)$, it follows $a = \nabla \log \phi$. 
\end{proof}

\section{Duality on $\T^d$}
\label{sec:4}
Let us now begin the proofs of our main results. The argument here will go smoothly due to compactness enabling global control of the density $p$. First, we will derive the necessary regularity on the potential $u$. Then, we will construct the dual multipliers and prove attainment. By combining these results, we can give a rate of convergence of the value functions and the $L^2$-error of the controls by directly connecting it with the regularity of $u$. In particular, at low regularities, the smoother $u$ is, the better our convergence rate. We conclude with a simple example showing sharpness of our rate.

\subsection{Regularity estimates}

As $a = \nabla u$, \eqref{FP} implies $u$ solves the (time-dependent) elliptic equation
\begin{align}
    \nabla \cdot (p \nabla u) = \frac{1}{2}\Delta p - \partial_t p - \nabla \cdot (pb). \label{4.1}
\end{align}
Since $p$ is uniformly elliptic, at each $t$, the spatial operator $u(t) \mapsto \nabla \cdot (p(t) \nabla u(t))$ is elliptic and of order $2$. Denote the RHS of \eqref{4.1} by $f$. As $p$ is smooth and $b \in H^1_t H^s_x$ for some $s > (d+1)/2$, $f \in H^1_t H^{s-1}_x$. Hence, the classical elliptic estimate \cite[Theorem V.11.1]{T23} gives
	\begin{align}
		\norm{u(t)}_{H^{s+1}(\T^d)} \leq C \paren{\norm{f(t)}_{H^{s-1}(\T^d)} + \norm{u(t)}_{H^1(\T^d)}} \quad \text{for a.e. $t$} \label{ellip}
	\end{align}
    for some constant $C$ depending on $d,s$, $\norm{p}_{L^\infty_t W^{s+1, \infty}_x}$, but not $u,f$. \textit{A priori,} $C$ may depend on $t$ through $p$, but continuity of $t \mapsto p(t)$ allows us to uniformly bound $\norm{p(t)}_{W^{s+1,\infty}_x}$ in the standard proof. We refer the reader to \cites{T23}{E22} for the proof of \eqref{ellip}.

We will use \eqref{ellip} to derive regularity for $u$ in \eqref{4.1} but before that, let us prove a useful lemma allowing us to absorb the $H^1$ norm on the right into the $H^{s-1}$ norm of the data.

From now on, we will write 
\begin{align*}
    \norm{\varphi}_s := \norm{\varphi}_{H^s_x(\T^d)}
\end{align*}
for the spatial $H^s_x$-norm unless otherwise noted. Recall as well that all unlabeled integrals are spatial over $\T^d$. 

\begin{lem} \label{lem:4.1}
    Let $s > (d+1)/2$ and $p \in C^\infty([0,1] \times \T^d)$ be positive. For almost every $t$, suppose $w(t) \in H^1_x$ is mean zero and solves
    \begin{align}
        \nabla \cdot (p(t) \nabla w(t)) = g(t) \label{4.3}
    \end{align}
    with $g(t) \in H^{s-1}_x$. Then $w(t) \in H^{s+1}_x$ and 
    \begin{align*}
        \norm{w(t)}_{s+1} \leq C \norm{g(t)}_{s-1}
    \end{align*}
    where $C$ depends on $s,p$, but not $w,g$, or $t$.
\end{lem}
\begin{proof}
    By \eqref{ellip}, 
    \begin{align*}
        \norm{w(t)}_{s+1} \lesssim_{s,p} \norm{g(t)}_{s-1} + \norm{w(t)}_1. 
    \end{align*}
    We claim it suffices to show $\norm{w(t)}_1 \lesssim_p \norm{g(t)}_{-1}$. Indeed, if this holds, as $H^{s-1} \subseteq H^{-1}$, 
    \begin{align*}
        \norm{w(t)}_{s+1} \lesssim_{s,p} \norm{g(t)}_{s-1} + \norm{g(t)}_{-1} \lesssim_p \norm{g(t)}_{s-1}.
    \end{align*}
    To prove the claim, suppose without loss of generality $\norm{w(t)}_1 > 0$. If it is zero, the bound trivially holds. For any $\varphi \in C^\infty(\T^d)$, the weak form of \eqref{4.3} is
    \begin{align*}
        \int p(t) \nabla w(t) \cdot \nabla \varphi \dx = - \int g(t) \varphi \dx.
    \end{align*}
    Both sides are bounded linear functionals on $H^1_x$, so by density, we can test with $\varphi = w(t,\cdot)$. This gives
    \begin{align*}
        \int p(t,x)\modu{\nabla w(t,x)}^2 \dx = - \int g(t,x) w(t,x) \dx = -\ip{g(t)}{w(t)}_{H^{-1}, H^1}
    \end{align*}
    where we view $g(t) \in H^{-1}_x$. As $w(t)$ has spatial mean zero, Poincar\'e gives
    \begin{align*}
        \norm{w(t)}_1^2 \lesssim \int \modu{\nabla w(t)}^2 \dx \leq \frac{1}{c} \int p(t,x) \modu{\nabla w(t,x)}^2 \dx \lesssim_p \norm{g(t)}_{-1} \norm{w(t)}_{1}.
    \end{align*}
    Dividing by $\norm{w(t)}_{1}$ closes. 
\end{proof}

\begin{thm}\label{thm:torus_reg}
   Let $b \in H^1_t H^s_x$ for some $s > (d+1)/2$ and $p \in C^\infty([0,1] \times \T^d)$ with $p> 0$. If $u \in L^2_t H^1_x$ has spatial mean zero for almost every $t$ and weakly solves \eqref{4.1}, then $u \in H^1_t H^{s+1}_x$ with 
    \begin{align}
        \norm{u}_{H^1_t H^{s+1}_x} \leq C( 1 + \norm{b}_{H^1_t H^s_x}) \label{eqn:torus_bound}
    \end{align}
    where the constant $C$ depends on finitely-many derivatives of $p$,
    \begin{align*}
        C = C\paren{s,d, \min_{[0,1] \times \T^d} p, \norm{p}_{H^1_t H^{s+1}_x}, \norm{p}_{H^2_t H^{s-1}_x}}.
    \end{align*} 
\end{thm}
\begin{proof}
    Let us first bound the data of \eqref{4.1}. Write the RHS as $f\in H^1_t H^{s-1}_x$. But we can derive a better bound on this norm. Write $p = p(t), f = f(t)$, and so forth. Since $p$ is smooth, we focus on the divergence term and observe
    \begin{align*}
        \norm{\nabla \cdot (pb)}^2_{L^2_t H^{s-1}_x} \lesssim_{s,p} \norm{b}_{L^2_t H^s_x}^2
    \end{align*}
    since $H^s_x$ is an algebra for $s > d/2$ (see \cite[Exercise IV.1.6]{T23}). For the same reasons,
    \begin{align*}
        \norm{f}_{L^2_t H^{s-1}_x} \leq \norm{\frac{1}{2}\Delta p - \partial_t p}_{L^2_t H^{s-1}_x} + \norm{\nabla \cdot (pb)}_{L^2_t H^{s-1}_x} \lesssim_{s,p} 1 + \norm{b}_{L^2_t H^s_x}.
    \end{align*}
    To bound $\partial_t f$, we can again focus on the divergence term in 
    \begin{align*}
        \partial_t f = \frac{1}{2} \Delta \partial_t p - \partial_t^2 p - \nabla \cdot \partial_t(pb).
    \end{align*}
    By the product rule and taking $H^{s-1}$-norms,
    \begin{align*}
        \norm{\nabla \cdot \partial_t(pb)}_{s-1} \leq \norm{(\partial_t p) b}_s + \norm{p\partial_t b}_s \lesssim_{s,p} \norm{b}_s + \norm{\partial_t b}_s
    \end{align*}
    where we bound the norms of $p$ by $\norm{p}_{C^1_t H^s_x}$. Thus,
    \begin{align}
        \norm{f}_{H^1_t H^{s-1}_x}^2 &\lesssim_{s,p} 1 + \norm{b}_{L^2_t H^s_x}^2 + \norm{\partial_t b}_{L^2_t H^s_x}^2 \lesssim 1 + \norm{b}_{H^1_t H^s_x}^2. \label{4.5}
    \end{align}

    To show $u$ admits a time derivative, it suffices to show there exists a constant $C > 0$ such that for $h \in (0,1)$,
    \begin{align*}
        \int_0^{1-h} \norm{\frac{u(t+h) - u(t)}{h}}_{H^{s+1}_x}^2 \dt \leq C
    \end{align*}
    for a constant $C$ uniform in $h$ by \cite{AK18} or \cite[Lemma A.3]{CM09}. Applying Lemma~\ref{lem:4.1} to $u$,
    \begin{align}
        \norm{u(t)}_{s+1} \lesssim_{s,p} \norm{f(t)}_{s-1} \implies \norm{u}_{L^2_t H^{s+1}_x} \lesssim_{s,p} \norm{f}_{L^2_t H^{s-1}_x} \label{eqn:4.6}
    \end{align}
    For $h > 0$, define the difference quotient
    \begin{align*}
        D_h u(t,x) := \frac{u(t +h ,x) - u(t,x)}{h}
    \end{align*}
    and $D_h p, D_h f$ analogously. Translating \eqref{4.1} in time and subtracting, 
    \begin{align*}
        \nabla \cdot (p(t+h) \nabla D_h u(t)) = D_hf(t) - \nabla \cdot ((D_hp)\nabla u).
    \end{align*}
    Applying Lemma~\ref{lem:4.1} to this with
    \begin{align*}
        w(t+h,x) = D_h u(t,x), \quad g(t+h,x) = D_hf(t,x) - \nabla \cdot ((D_hp)\nabla u)(t,x),
    \end{align*}
    we get 
    \begin{align*}
        \norm{D_hu(t)}_{s+1} \lesssim_{s,p} \norm{g(t+h)}_{s-1} \leq \norm{D_hf(t)}_{s-1} + \norm{(D_hp(t)) \nabla u(t)}_s.
    \end{align*}
    By smoothness of $p$,
    \begin{align*}
        \norm{D_hp(t)}_s \leq \int_0^1 \norm{\partial_t p(t+\theta h)}_s \,d\theta \leq \norm{\partial_t p}_{L^\infty_t H^s_x}.
    \end{align*}
    Hence,
    \begin{align}
        \norm{D_h u(t)}_{s+1} \lesssim_{s,p} \norm{D_h f(t)}_{s-1} + C_{s,p} \norm{u(t)}_{s+1} \leq \norm{D_h f(t)}_{s-1} + C_{s,p} \norm{f(t)}_{s-1}. \label{4.7}
    \end{align}
    By Jensen's inequality,
    \begin{align*}
        \norm{D_h f(t)}_{s-1}^2 \leq \frac{1}{h}\int_t^{t+h} \norm{\partial_r f(r)}_{s-1}^2 \,dr \implies \int_0^{1-h} \norm{D_h f(t)}_{s-1}^2 \dt \leq \norm{\partial_r f(r)}_{L^2_t H^{s-1}_x}^2.
    \end{align*}
    Integrating \eqref{4.7} in $t$,
    \begin{align*}
        \int_0^{1-h} \norm{D_h u(t)}_{s+1}^2 \dt \lesssim_{s,p} \norm{\partial_t f}_{L^2_t H^{s-1}_x}^2 + \norm{f}^2_{L^2_t H^{s-1}_x} \lesssim_{s,p} 1 + \norm{b}_{H^1_t H^s_x}^2.
    \end{align*}
    The RHS is uniform in $h$ so $\partial_t u \in L^2_t H^{s+1}_x$. Combining this with \eqref{eqn:4.6} shows \eqref{eqn:torus_bound}.
\end{proof}

\subsection{Dual attainment} Define 
\begin{align*}
    F(t,x) := -\paren{\partial_t + L_t}u - \frac{1}{2}\modu{\nabla u}^2
\end{align*}
and
\begin{align*}
    A(X_{[0,1]}) := u(1,X_1) - u(0,X_0) + \int_0^1 F(t,X_t) \dt. 
\end{align*}
Then by a Sobolev-It\^o formula (see Appendix),
\begin{align*}
    \log \frac{dQ}{dR} = \int_0^1 \nabla u(t, X_t) \,dW_t - \frac{1}{2}\int_0^1 \modu{\nabla u(t, X_t)}^2 \,dt = A(X_{[0,1]})
\end{align*}
$R$-a.s.

Recall from Section~\ref{sec:2} that strong duality holds for the multi-marginal problem
\begin{align*}
	V^n(\mu) = \sup_{\varphi_0,\ldots,\varphi_n} \sum_{i=0}^n \int \varphi_i \,d\mu_{t_i} - \log \E^R\brac{\exp\paren{\sum_{i=0}^n \varphi_i(X_{t_i})}}
\end{align*}
where $\varphi_i \in L^1(\mu_{t_i})$. This suggests the following formulation of the Br\"odinger dual:
\begin{multline*}
	D(\mu) := \sup_{\alpha, \beta, \gamma} 
		\ip{\alpha}{\mu_0} + \ip{\beta}{\mu_1} + \int_0^1 \int \gamma(t,x) \,d\mu_t \dt \\
		 - \log \E^R\brac{\exp\paren{\alpha(X_0) + \beta(X_1) + \int_0^1 \gamma(t,X_t)\dt}}
\end{multline*}
where the sup is taken over triples $\alpha, \beta \in H^{s+1}(\T^d)$ and $\gamma \in L^2([0,1], H^{s-1}(\T^d))$. By Sobolev embedding, $H^{s+1} \hookrightarrow C^{1,a}$ for any H\"older exponent $a \leq 1/2$ so the gradients are classical for a dual maximizer.

\begin{prop}[Weak Duality] \label{prop:weak_dual_torus}
	Let $V$ denote the primal value for the Br\"odinger problem. Then $D \leq V$.
\end{prop}
\begin{proof}
	Let $Q$ be feasible for $V$ and $(\alpha, \beta, \gamma)$ feasible for $D$. Let
	\begin{align*}
		G(X) := \alpha(X_0) + \beta(X_1) + \int_0^1 \gamma(t,X_t) \dt.
	\end{align*}
	Taking expectations,
	\begin{align*}
		\E^Q[G(X)] = \ip{\alpha}{ \mu_0} + \ip{\beta}{\mu_1} + \int_0^1 \int \gamma(t,x) \,d\mu_t \dt.
	\end{align*}
	The variational inequality for entropy gives
	\begin{align}
		\mathcal H(Q\mid R) \geq \E^Q[G] - \log \E^R[e^G]. \label{4.8}
	\end{align}
	Taking inf over $Q$ and sup over $(\alpha, \beta, \gamma)$ gives the inequality.
\end{proof}

Observe that taking $(\alpha, \beta, \gamma) = (-u(0,\cdot), u(1,\cdot), F)$ in the variational inequality saturates it and we are left with equality. Hence, $(-u(0,\cdot), u(1,\cdot), F)$ attains the dual and strong duality immediately follows. With this, the proof of Theorem~\ref{thm:2.1} is complete.

\begin{prop}[Strong Duality]
	We have strong duality for the Br\"odinger problem:
	\begin{align*}
		V(\mu) = D(\mu).
	\end{align*}
\end{prop}


\begin{rmk}
    We conclude this part with some remarks on the regularity. In the case when $b$ is smooth, in particular when $b= 0$ ($R$ is Brownian motion), we can take $s \to \infty$ so Theorem~\ref{thm:torus_reg} implies arbitrarily high spatial regularity of $u$. Then $F$ is also pointwise smooth after differentiating repeatedly in time. In this setting, the dual class of $D$ can be taken over smooth functions. 

    On the contrary, if we weaken the regularity assumption, Theorem~\ref{thm:torus_reg} still holds for $s > d/2$. In this case, we still preserve the H\"older continuity of $b$ so the SDE for $X$ is strongly solvable, and $u(t) \in H^{s+1}_x$. However, at low regularities in low dimensions (ex: $d=1$ and $s \in (1/2, 1)$), the Laplacian term in $F$ places it in a negative Sobolev space. To prevent this, we ask for a little more regularity on $b$, but it is not necessary to require a whole derivative.
\end{rmk}

\subsection{Convergence rates}
Once we know the regularity on $u$, this gives us a rate of convergence of the discrete problem. 

\begin{thm}\label{thm:torus_rates}
    Let \(s>(d+1)/2\) and \(b\in H^1([0,1], H^s(\T^d))\). Let the Br\"odinger optimal law be $Q$ with control $\alpha_t = \nabla u(t,X_t)$ where $u \in H^1([0,1], H^{s+1}(\T^d))$. Let $Q^n$ and $\alpha^n$ be the multi-marginal optimal law and control, respectively, with uniform partition $\norm{\Pi_n} = 1/n$. Then,
    \begin{align*}
        V(\mu) - V^n(\mu) = \frac{1}{2}\norm{\alpha - \alpha^n}_{L^2(Q\otimes \dt)}^2 = O(n^{-\min(s,2)})
    \end{align*}
    where the implicit constant depends only on $s, \norm{p}_{L^\infty_{t,x}}, \norm{b}_{L^\infty_tH^s_x}, \norm{u}_{H^1_t H^{s+1}_x}$.
\end{thm}
\begin{proof}
    On $[t_{i-1}, t_i]$, define
    \begin{align*}
        v_i(t,x) := \log \E^R\brac{e^{u(t_i, X_{t_i})} \mid X_t = x}, \quad f_i(x) := e^{u(t_i, x)}.
    \end{align*}
    Observe that $v_i(t_i, x) = u(t_i ,x)$ and $v_i$ classically solves
    \begin{align*}
        (\partial_t + L_t)v_i + \frac{1}{2}\modu{\nabla v_i}^2 = 0 \quad\text{on }(t_{i-1}, t_i)\times \T^d.
    \end{align*}
    Consider the two-parameter semigroup
    \begin{align*}
        P_{t,t_i} f(x) := \E^R\brac{f(X_{t_i}) \mid X_t =x}.
    \end{align*}
    For each $t_i$, we have the semigroup equation $\partial_r P_{r,t_i} = -L_r P_{r,t_i}$ and can write $v_i(t) = \log P_{t, t_i}f_i$.

    This proof is quite involved, so let us first give the overall strategy before proceeding with the estimates. By Proposition~\ref{prop:3.7}, we first decompose the value gap into differences of $L^2$ control energies on the subintervals,
    \begin{align*}
        V(\mu) - V^n(\mu) = \frac{1}{2}\sum_i \paren{\E^Q\brac{\int_{t_{i-1}}^{t_i} \modu{\alpha_t}^2 \dt} - \E^{Q^n} \brac{\int_{t_{i-1}}^{t_i} \modu{\alpha_t^n}^2 \dt}}.
    \end{align*}
    Since the HJB for $u$ contains a forcing term $F$, we approximate $u$ by $v_i$ on each subinterval as $v_i$ solves the unforced HJB and agrees with $u$ at each subinterval terminal time. Applying It\^o's formula under $Q$ and $Q^n$, we can use the shared endpoint marginals to cancel the endpoint terms and replace the multi-marginal control with the approximating gradient $\nabla v_i$,
    \begin{align*}
        V(\mu) - V^n(\mu) \leq \frac{1}{2}\sum_i \int_{t_{i-1}}^{t_i} \int \modu{\nabla u(t,x) - \nabla v_i(t)}^2 \,d\mu_t \dx.
    \end{align*}
    We can then split the gradient difference as
    \begin{align*}
        \nabla u(t) - \nabla v_i(t) = \paren{\nabla u(t) - \nabla u(t_i)} + \paren{\nabla u(t_i) - \nabla v_i(t)}.
    \end{align*}
    The first term is just a time increment which we will bound using continuity of $u$. The second term is an endpoint term and the comparison is a similar idea. We introduced $v_i$ by dropping the extra forcing term in the HJB. To estimate the endpoint term, we will compare $P_{t,t_i}$ with the heat semigroup, which drops the drift $b$ and evolves the same terminal data. Unlike with $u$, the key is to get a uniform bound in $H^{s+1}$ up to the endpoint $t_i$. The drift contributes an $O(t_i -t)$ error in $H^1_x$, and the heat increment contributes $O((t_i - t)^{\min(s,2)/2})$. Squaring and summing, endpoint term contributes $O(n^{-\min(s,2)})$, while the time component contributes $O(n^{-2})$.

    Let us first decompose the value gap. As $v_i$ is a classical solution, using feasibility of $Q$ and applying It\^o's formula,
    \begin{align*}
        \int v_i(t_i) \,d\mu_{t_i} - \int v_i(t_{i-1}) \,d\mu_{t_{i-1}} &= \E^Q\brac{v_i(t_i, X_{t_i}) - v_i(t_{i-1}, X_{t_{i-1}})}\\ 
        &= \E^Q\brac{\frac{1}{2}\int_{t_{i-1}}^{t_i} \modu{\alpha_t}^2 - \modu{\alpha_t - \nabla v_i(t,X_t)}^2 \dt}.
    \end{align*}
    Performing the same calculation but under $Q^n$, we get the same as above except with $Q^n$ and $\alpha^n$ on the RHS. Since the LHS above is the same under $Q$ and $Q^n$, 
    \begin{multline*}
        \E^Q\brac{\frac{1}{2}\int_{t_{i-1}}^{t_i} \modu{\alpha_t}^2 \dt} - \E^{Q^n}\brac{\frac{1}{2}\int_{t_{i-1}}^{t_i} \modu{\alpha_t^n}^2 \dt} \\
        = \E^Q\brac{\frac{1}{2}\int_{t_{i-1}}^{t_i} \modu{\alpha_t - \nabla v_i(t,X_t)}^2 \dt} - \E^{Q^n}\brac{\frac{1}{2}\int_{t_{i-1}}^{t_i} \modu{\alpha_t^n - \nabla v_i(t,X_t)}^2 \dt}.
    \end{multline*}
    Summing, the LHS is exactly the difference in values. The second term on the right is nonpositive, so we can drop it to get
    \begin{align*}
        V(\mu) - V^n(\mu) &\leq \sum_i \E^Q\brac{\frac{1}{2}\int_{t_{i-1}}^{t_i} \modu{\alpha_t - \nabla v_i(t,X_t)}^2 \dt} \\
        &= \frac{1}{2} \sum_i \int_{t_{i-1}}^{t_i} \int \modu{\nabla u(t,x) - \nabla v_i(t,x)}^2 \,d\mu_t \dt \\
        &\leq \frac{\norm{p}_{L^\infty_{t,x}}}{2} \sum_i \int_{t_{i-1}}^{t_i} \norm{\nabla u(t) - \nabla v_i(t)}^2_{L^2_x} \dt.
    \end{align*}
    Splitting the integrand, we have
    \begin{align}
        V(\mu) - V^n(\mu) \leq \norm{p}_{L^\infty_{t,x}} \sum_i \int_{t_{i-1}}^{t_i} \norm{\nabla u(t) - \nabla u(t_i)}^2_{L^2_x} + \norm{\nabla u(t_i) - \nabla v_i(t)}_{L^2_x}^2 \dt. \label{eqn:4.9}
    \end{align}
    For the time increment, as $u \in H^1_t H^{s+1}_x$, by Cauchy-Schwarz
    \begin{align*}
        \norm{\nabla u(t_i) - \nabla v(t)}_{L^2_x}^2 \leq (t_i - t) \int_{t_{i-1}}^{t_i} \norm{\nabla \partial_r u(r)}_{L^2_x}^2 \,dr.
    \end{align*}
    Integrating in $t$, 
    \begin{align}
        \int_{t_{i-1}}^{t_i} \norm{\nabla u(t_i) - \nabla u(t)}_{L^2_x}^2 \dt \leq \frac{1}{2n^2} \int_{t_{i-1}}^{t_i} \norm{\nabla \partial_r u(r)}_{L^2_x}^2 \,dr \label{eqn:4.10}
    \end{align}
    since our partition is of size $1/n$.

    To bound the second term in \eqref{eqn:4.9}, we will decompose the backwards flow into a purely heat component from $e^{r \Delta/2}$ and a drift component. By the semigroup equation for $P$,
    \begin{align*}
        \frac{d}{dr}\paren{e^{(r-t)\Delta/2} P_{r, t_i} f_i} &= e^{(r-t)\Delta/2}\paren{\frac{\Delta}{2} - L_r}P_{r,t_i} f_i \\
        &= -e^{(r-t)\Delta /2}(b(r) \cdot \nabla)P_{r,t_i}f_i.
    \end{align*}
    Integrating in $r$, we get the Duhamel-type identity
    \begin{align}
        P_{t,t_i} f_i = e^{(t_i - t)\Delta/2}f_i + \int_t^{t_i} e^{(r-t)\Delta/2}[b(r) \cdot \nabla P_{r,t_i}f_i]\,dr. \label{eqn:4.11}
    \end{align}

    First, let us get a uniform $H^{s+1}_x$ bound from the above. We cannot directly take $H^{s+1}_x$-norms in \eqref{eqn:4.11} because $P_{t,t_i}f_i$ appears also in the integral on the right. Instead, we will construct a solution in $C([t_{i-1}, t_i], H^{s+1})$ using fixed point arguments and then identify it with $P_{t,t_i}f_i$. For $w \in C_t H^{s+1}_x = C([t_{i-1}, t_i], H^{s+1})$, define the map
    \begin{align}
        \Phi(w)(t) := e^{(t_i - t)\Delta/2}f_i + \int_t^{t_i} e^{(r-t)\Delta/2}[b(r) \cdot \nabla w(r)] \,dr. \label{eqn:Phi}
    \end{align}
    Taking $H^{s+1}$-norms in the integrand, heat smoothing \cite[Proposition A.16]{BV22} gives
    \begin{align*}
        \norm{e^{(r-t)\Delta/2}[b(r) \cdot \nabla w(r)]}_{s+1} \lesssim_s (r-t)^{-1/2}\norm{b(r)}_s \norm{w(r)}_{s+1}.
    \end{align*}
    Hence for each $t$,
    \begin{align}
        \norm{\Phi(w)(t)}_{s+1} \lesssim_s \norm{f_i}_{s+1} + \frac{1}{\sqrt{n}} \norm{b}_{L^\infty_t H^s_x} \norm{w}_{L^\infty_t H^{s+1}_x} \label{eqn:Phi_bound}
    \end{align}
    so $\Phi : C_t H^{s+1}_x \to C_t H^{s+1}_x$. Moreover,
    \begin{align*}
        \norm{\Phi(w) - \Phi(v)}_{C_t H^{s+1}_x} &\lesssim_s \frac{1}{\sqrt{n}} \norm{b}_{L^\infty_t H^s_x} \norm{w-v}_{C_t H^{s+1}_x}
    \end{align*}
    so for sufficiently large $n$, $\Phi$ is a contraction. By Banach fixed point theorem, there exists a unique fixed point $w \in C_t H^{s+1}_x$. In particular,
    \begin{align*}
        \sup_{t \in [t_{i-1}, t_i]} \norm{w(t)}_{s+1} \lesssim \norm{f_i}_{s+1}
    \end{align*}
    since $n$ large allows us to absorb the term on the RHS of \eqref{eqn:Phi_bound} to the LHS. By continuity of $u(t)$, the RHS is also bounded uniformly in $i$. It remains to identify $w(t) = P_{t,t_i} f_i$.

    The fixed point property implies $w$ distributionally solves 
    \begin{align*}
        \begin{cases}
            (\partial_t + L_t)w = 0 \\
            w(t_i) = f_i
        \end{cases} \quad \text{on } (t_{i-1}, t_i) \times \T^d.
    \end{align*}
    Indeed, testing \eqref{eqn:Phi} and differentiating in time immediately gives the weak equation. By Sobolev embedding, $C_t H^{s+1}_x \hookrightarrow C_t C^1_x$ so let $\varphi_\varepsilon \in C^\infty(\T^d)$ be a spatial mollifier for $\varepsilon > 0$ and write $w_\varepsilon = \varphi_\varepsilon \ast w$. Convolving the above equation gives
    \begin{align*}
        (\partial_t + L_t) w_{\varepsilon} = b \cdot \nabla w_\varepsilon - \varphi_\varepsilon \ast (b \cdot \nabla w) =: R_\varepsilon.
    \end{align*}
    Note that $R_\varepsilon$ is uniformly bounded by continuity of $b, \nabla w$. As $\nabla w, b\cdot \nabla w$ are uniformly continuous,
    \begin{align*}
        \nabla w_\varepsilon \to \nabla w \bigand \varphi_\varepsilon \ast (b \cdot \nabla w) \to b \cdot \nabla w
    \end{align*}
    uniformly in $(t,x)$. Hence, $R_\varepsilon \to 0$ uniformly. As $w_\varepsilon$ is sufficiently regular, classic It\^o's formula for $t \in (t_{i-1}, t_i)$ under $R$ gives
    \begin{align*}
        w_\varepsilon(t_i, X_{t_i}) - w_\varepsilon(t,X_t) = \int_t^{t_i} (\partial_t + L_t)w_\varepsilon(r,X_r) \,dr + \int_t^{t_i} \nabla w_\varepsilon(r,X_r) \,dW_r
    \end{align*}
    Since $\nabla w_\varepsilon$ is bounded, the stochastic integral term is a true martingale. For any $(t,x) \in [t_{i-1}, t_i] \times \T^d$, we can take conditional expectations to get
    \begin{align*}
        \E^R[w_\varepsilon(t_i, X_{t_i}) \mid X_t = x] - w_\varepsilon(t,x) = \E^R\brac{\int_t^{t_i} R_\varepsilon(r,X_r) \,dr \;\middle|\; X_t =x}.
    \end{align*}
    As $w_\varepsilon \to w$ and $R_\varepsilon$ uniformly, sending $\varepsilon \to 0$ in the above gives
    \begin{align*}
        w(t,x) = \E^R[w(t_i, X_{t_i}) \mid X_t = x].
    \end{align*}
    By the terminal condition for $w$,
    \begin{align*}
        w(t,x) = \E^R[f_i(X_{t_i}) \mid X_t =x] = P_{t,t_i} f_i(x)
    \end{align*}
    where this holds pointwise a.e. since $R_t \sim \dx$ and $(t,x)$ was arbitrary. 

    Now subtract $f_i$ in \eqref{eqn:4.11},
    \begin{align*}
        (P_{t,t_i} - I)f_i = (e^{(t_i - t)\Delta/2} - I)f_i + \int_t^{t_i} e^{(r-t)\Delta/2}[b(r) \cdot \nabla P_{r,t_i}f_i]\,dr
    \end{align*}
    where $I$ is the identity. Let us bound this in $H^1_x$. For the first term, recall $e^{r\Delta/2} - I$ has Fourier multiplier $e^{-2\pi^2 r \modu{k}^2} -1$ \cite{BV22}. For $z \ge 0$,
    \begin{align*}
        1 - e^{-z} \leq \min(z,1) \leq z^{\min(s,2)/2}
    \end{align*}
    where the second inequality follows by considering $z \ge 1$ and $0 \le z \le 1$. This choice of exponent allows us to recover the $H^{s+1}$ norm of $f_i$ as 
    \begin{align*}
        \norm{(e^{(t_i - t)\Delta/2} - I)f_i}_1^2 &\sim_s \sum_{k \in \Z^d} (1+\modu{k}^2) \lvert e^{-2\pi^2(t_i - t)\modu{k}^2} - 1 \rvert^2 \lvert \widehat{f_i}(k) \rvert^2 \\
        &\leq \sum_k (1+\modu{k}^2)(2\pi^2 (t_i -t)\modu{k}^2)^{\min(s,2)}\lvert \widehat{f_i}(k) \rvert^2 \\
        &\lesssim (t_i -t)^{\min(s,2)} \norm{f_i}_{s+1}^2
    \end{align*}
    where $\widehat{f_i}$ is the Fourier transform of $f_i$. For the integral, note $H^{s} \subset H^1$ so by the uniform bound above,
    \begin{align*}
        \int_t^{t_i} \norm{e^{(r-t)\Delta/2}[b(r) \cdot \nabla P_{r,t_i}f_i]}_1 \,dr &\leq \int_t^{t_i} \norm{b(r) \cdot \nabla P_{r,t_i}f_i}_s \,dr\\
        &\lesssim_s \int_t^{t_i} \norm{b(r)}_s \norm{P_{r,t_i}f_i}_{s+1} \,dr\\
        &\lesssim_{s,b} t_i -t \\
        &\leq (t_i -t)^{\min(s,2)/2}
    \end{align*}
    since $t_i -t \leq 1/n \leq 1$ and $\min(s,2)/2 \leq 1$. Thus,
    \begin{align*}
        \norm{(P_{t,t_i} - I)f_i}_1 \lesssim_{s,b} \paren{1 + \norm{f_i}_{s+1}}(t_i -t)^{\min(s,2)/2} \lesssim (t_i -t)^{\min(s,2)/2}
    \end{align*}
    where we that $\norm{f_i}_{s+1}$ is bounded uniformly in $i$.

    Now we can bound the second term in \eqref{eqn:4.9},
    \begin{align*}
        \nabla v_i(t) - \nabla u(t_i) &= \nabla \log P_{t,t_i}f_i - \nabla \log f_i \\
        &= \frac{\nabla (P_{t, t_i} - I)f_i}{P_{t,t_i} f_i} - \frac{\nabla f_i}{f_i P_{t,t_i} f_i}(P_{t,t_i} - I)f_i
    \end{align*}
    where $\nabla \log \varphi = \nabla \varphi/\varphi$. Let $m:= \inf_{t,x} e^{u(t,x)} > 0$. Then $f_i, P_{t,t_i} f_i \ge m$. Since $s > d/2$, $H^{s+1}_x \subset H^s_x \hookrightarrow L^\infty_x$ by Sobolev embedding, so $\norm{u(t_i)}_{L^\infty_x}, \norm{\nabla u(t_i)}_{L^\infty_x} < \infty$. Hence,
    \begin{align*}
        \norm{\nabla f_i}_{L^\infty_x} = \lVert e^{u(t_i)} \nabla u(t_i) \rVert_{L^\infty_x} < \infty.
    \end{align*}
    Taking the $L^2_x$-norm,
    \begin{align}
        \norm{\nabla v_i(t) - \nabla u(t_i)}_{L^2_x} &\leq \paren{\frac{1}{m} + \frac{\norm{\nabla f_i}_{L^\infty_x}}{m^2}}\norm{(P_{t, t_i} - I)f_i}_1 \notag \\
        &\lesssim_{s,b} (t_i - t)^{\min(s,2)/2}. \label{eqn:4.12}
    \end{align}

    Using \eqref{eqn:4.10} and \eqref{eqn:4.12} in \eqref{eqn:4.9},
    \begin{align*}
        V(\mu) - V^n(\mu) &\leq \norm{p}_{L^\infty_{t,x}} \paren{\frac{1}{2n^2} \sum_i \int_{t_{i-1}}^{t_i} \norm{\nabla \partial_r u(r)}_{L^2_x}^2 \dt + C_{s,b} \sum_i \int_{t_{i-1}}^{t_i} (t_i -t)^{\min(s,2)} \dt} \\
        &\leq \norm{p}_{L^\infty_{t,x}} \paren{\frac{\norm{\nabla \partial_t u}_{L^2_{t,x}}^2}{2n^2} + \frac{C_{s,b}}{n^{\min(s,2)}}}
    \end{align*}
    giving the claim. 
\end{proof}

This rate is sharp. One intuitive way to see this is by Taylor expanding $\nabla(u - v_i)$ in time,
\begin{align*}
    \nabla u(t) - \nabla v_i(t) = (t-t_i)\nabla F(t_i) + O((t_i - t)^2)
\end{align*}
by the respective HJBs. So whenever $\nabla F(t_i) \neq 0$ (i.e., at the jump times), squaring and integrating the above gives an $O(n^{-2})$ contribution that does not vanish.

The following example gives an explicit demonstration of the sharpness. 

\begin{exam}
    Consider $d=1$ and zero drift $b=0$. Suppose we use a uniform grid $\norm{\Pi_n} = 1/n$ and prescribe time-homogeneous constraints with density
    \begin{align*}
        p(x) = 1 + \frac{1}{2}\cos(2\pi x).
    \end{align*}
    Then, the rate from Theorem~\ref{thm:torus_rates} is sharp; that is,
    \begin{align*}
        \liminf_{n \to \infty} n^2(V(\mu) - V^n(\mu)) \ge C > 0
    \end{align*}
    for some constant $C$ independent of $n$.
\end{exam}
\begin{proof}
    With marginal constraints given by $p$, the Br\"odinger problem has optimal control
    \begin{align*}
        \alpha_t = \frac{1}{2}\nabla \log p(X_t)
    \end{align*}
    by \eqref{4.1}. The optimal Br\"odinger value is then
    \begin{align*}
        V(\mu) = \frac{1}{8} \int_{\T^d} \frac{\modu{p'}^2}{p} \dx > 0 .
    \end{align*}

    Now let us construct a competitor for the multi-marginal problem whose cost is lower than $V(\mu)$ by $1/n^2$. The idea is that since the intermediate times between partition points are unconstrained, we will smoothly perturb $p$ and then reverse the perturbation before the next partition point. Define the differentiable function $\tau$ on $[0,1]$ where, on each subinterval $[t_{i-1}, t_i]$,
    \begin{align*}
        \tau(t) = (t_i - t)(t - t_{i-1}).
    \end{align*}
    Observe that $0 \leq \tau \leq 1/(4n^2)$ and $\modu{\tau'} \leq 2/n$. Define also
    \begin{align*}
        f(t,x) = 1 + \frac{1}{2}e^{-2\pi^2 \tau(t)}\cos(2\pi x).
    \end{align*}
    At each partition time, this agrees with the prescribed density: $f(t_i,x) = f(t_{i-1},x) = p(x)$. Using this, consider the control 
    \begin{align*}
        \alpha^n_t := \frac{1-\tau'(t)}{2} \partial_x \log f(t,X_t).
    \end{align*}
    By Fokker-Planck, the process with control $\alpha^n_t$ has marginals $f(t,x) \dx$ and hence the correct marginals at each $t_i$. The control is adapted and square integrable since $\tau'(t)$ and $\partial_x \log f(t,x)$ are bounded and continuous functions. Hence, this control is feasible for the multi-marginal problem.

    Observe that
    \begin{align*}
        \partial_x f = e^{-2\pi^2 \tau}p' \bigand f \ge e^{2\pi^2 \tau}p,
    \end{align*}
    which gives 
    \begin{align*}
        V^n(\mu) \leq V(\mu) \int_0^1 e^{-2\pi^2 \tau}(1 - \tau')^2 \dt.
    \end{align*}
    By symmetry about the midpoint, the cross term in the square vanishes. Taylor expanding the exponential,
    \begin{align*}
        V^n(\mu) \leq V(\mu) \int_0^1 \paren{1 - 2\pi^2 \tau + O(\modu{\tau}^2)}(1 + \modu{\tau'}^2) \dt.
    \end{align*}
    Since $\tau = O(n^{-2})$ and $\tau' = O(n^{-1})$, $\tau \modu{\tau'}^2 = O(n^{-4})$ and so the integral becomes
    \begin{align*}
        \int_0^1 1 + \modu{\tau'}^2 - 2\pi^2 \tau \dt + O(n^{-4}).
    \end{align*}
    Each term can be computed explicitly:
    \begin{align*}
        \int_0^1 \modu{\tau'}^2 \dt = \frac{1}{3n^2} \bigand \int_0^1 \tau \dt = \frac{1}{6n^2},
    \end{align*}
    Hence,
    \begin{align*}
        V^n(\mu) \leq V(\mu)\paren{1 + \frac{1}{3n^2} - \frac{\pi^2}{3n^2}} + O(n^{-4}).
    \end{align*}
    Rearranging, 
    \begin{align*}
        \frac{\pi^2 -1}{3n^2} V(\mu) \leq V(\mu) - V^n(\mu) + O(n^{-4}).
    \end{align*}
    The LHS is strictly positive, so multiplying by $n^2$ and taking $\liminf$ gives the claim. 
\end{proof}

This example also illustrates why smoothness cannot improve the rate above quadratic. Indeed, both the marginal density $p$ and the drift $b$ are smooth, but the rate cannot be improved to even $o(n^{-2})$.
    
\renewcommand{\thesection}{\Alph{section}}
\setcounter{section}{0}

\section{Appendix}
\label{sec:appendix}
A straightforward smooth approximation gives the It\^o lemma from Section~\ref{sec:4}. This requires a small argument because extending the classical lemma to weakly differentiable functions often needs certain integrability criteria. See for example \cite[Theorem 3.7]{KR05}. We claim no novelty for this result, but we provide a proof for the reader's convenience.

\begin{lem}[It\^o's formula]
    Let $R$ be the law of 
    \begin{align*}
        dX_t = b(t,X_t) \dt + dW_t
    \end{align*}
    where $b: [0,1]\times \R^d \to \R^d$ is bounded. If $u \in H^1_t H^{s+1}_{loc,x}$ for some $s > (d+1)/2$, then
    \begin{align*}
        u(t,X_t) - u(0,X_0) = \int_0^t \paren{\partial_r u + b\cdot \nabla u + \frac{1}{2}\Delta u}(r,X_r) \dt + \int_0^t \nabla u(r,X_r) \,dW_r
    \end{align*}
    holds $R$-a.s. for all $t \in [0,1]$.
\end{lem}
\begin{proof}
    Let $u_n \in C^\infty([0,1] \times \R^d)$ be such that $u_n \to u$ in $H^1_t H^{s+1}_{loc,x}$. By the classical It\^o formula,
    \begin{align}
        u_n(t,X_t) - u_n(0,X_0) = \int_0^t \paren{\partial_r u_n + b\cdot \nabla u_n + \frac{1}{2}\Delta u_n}(r,X_r) \dt + \int_0^t \nabla u_n(r,X_r) \,dW_r. \label{eqn:A.1}
    \end{align}
    Pick $M > 0$ and consider the stopping time
    \begin{align*}
        \tau_M := \inf\{t \ge 0 : \modu{X_t} \ge M\} \wedge 1
    \end{align*}
    where $a \wedge b := \min(a,b)$. The argument is standard: we localize and then take limits in $n$ in each term above. Let $B_M := \{\modu{x} < M\}$ for $M > 0$.

    Sobolev embedding gives $H^1_t H^{s+1}_x(\overline{B_M}) \hookrightarrow C_t C^1_x(\overline{B_M})$ so the left side of \eqref{eqn:A.1} converges $R$-a.s. uniformly in $t$. With $b$ bounded, the same reasoning gives the convergence of the localized drift term:
    \begin{align*}
        \norm{b}_{L^\infty_{t,x}} \sup_{t \in [0,1]} \int_0^{t \wedge \tau_M} \modu{\nabla u_n(r,X_r) - \nabla u(r,X_r)} \,dr \leq \norm{b}_{L^\infty_{t,x}} \sup_{[0,1] \times \overline{B_M}} \modu{\nabla(u_n -u)(t,x)} \to 0.
    \end{align*}
    Similarly, the time derivative term converges after localizing:
    \begin{align*}
        \sup_{t \in [0,1]} \int_0^{t \wedge \tau_M} \modu{\partial_r(u_n -u)(r,X_r)} \,dr \leq \norm{\partial_t (u_n -u)}_{L^2_t L^\infty_x(\overline {B_M})} \to 0.
    \end{align*}

    For the stochastic integral, define
    \begin{align*}
        Y_t^n := \int_0^{t \wedge \tau_M} \nabla (u_n -u)(r,X_r) \,dW_r.
    \end{align*}
    This is a square-integrable martingale so by the Burkholder-Davis-Gundy inequality \cite{KS91},
    \begin{align*}
        \E^R\brac{\sup_{t \in [0,1]} \modu{Y_t^n}^2} &\lesssim \E^R\brac{\int_0^{\tau_M} \modu{\nabla (u_n -u)(r,X_r)}^2 \,dr} \leq \norm{\nabla (u_n - u)}_{L^\infty([0,1] \times \overline{B_M})}^2
    \end{align*}
    which tends to zero.

    It remains to control the Laplacian term. As $b$ is bounded, Novikov's condition is satsified so Girsanov's theorem guarantees that the measure $P$ with density 
    \begin{align*}
        \frac{dP}{dR} := \mathcal E\paren{\int_0^\cdot -b(r,X_r) \,dW_t}_1
    \end{align*}
    defines an equivalent probability measure supporting a $P$-Brownian motion:
    \begin{align*}
        B_t := W_t + \int_0^t b(r,X_r) \,dr = X_t - X_0.
    \end{align*} 
    Thus, it suffices to show
    \begin{align*}
        \E^P\brac{\sup_t \modu{\int_0^{t \wedge \tau_M} \Delta (u_n - u)(r,X_r) \,dr}} \to 0.
    \end{align*}
    By equivalence, we have $P \circ X_0^{-1} = \mu_0$. Let
    \begin{align*}
        \Phi(t,y) := \frac{1}{(2\pi t)^{d/2}}\exp\paren{-\frac{\modu{y}^2}{2t}}
    \end{align*}
    be the heat kernel. As $B_t$ is independent of $\F_0$, for any integrable $g$,
    \begin{align*}
        \E^P[g(X_t) \mid X_0] = \E^P[g(B_t + X_0) \mid X_0] = \int_{\R^d} g(x) \Phi(t, x-X_0) \dx .
    \end{align*}
    Taking expectations in $P$,
    \begin{align*}
        \E^P[g(X_t)] = \int_{\R^d \times \R^d} g(x) \Phi(t,x-y) \,d\mu_0(y) \dx = \int_{\R^d} g(x) (\Phi(t,\cdot)\ast \mu_0)(x) \dx
    \end{align*}
    and so under $P$, $X_t$ has marginal $P \circ X_t^{-1}(dx) = (\Phi(t,\cdot) \ast \mu_0)(x) \dx$, where for each $t$, $\Phi(t,\cdot ) \ast \mu_0$ is the function 
    \begin{align*}
        (\Phi(t,\cdot) \ast \mu_0)(x) := \int_{\R^d} \Phi(t, x-y) \,d\mu_0(y).
    \end{align*}
    Write $f_n := \Delta(u_n -u)$. Then,
    \begin{align*}
        \E^P\brac{\sup_t \modu{\int_0^{t \wedge \tau_M} f_n(r,X_r) \,dr}} &\leq \E^P\brac{\int_0^{\tau_M} \modu{f_n(r,X_r)} \,dr} \\
        &\leq \E^P\brac{\int_0^1 1_{\{X_r \in B_M\}} \modu{f_n(r,X_r)} \,dr} \\
        &= \int_0^1 \int_{B_M} \modu{f_n(t,x)}(\Phi(t,\cdot) \ast \mu_0)(x) \dx \dt \\
        &\leq \int_0^1 \norm{f_n(t)}_{L^{2d}(B_M)} \norm{\Phi(t) \ast \mu_0}_{L^{(2d)'}(B_M)} \dt
    \end{align*}
    where $(2d)' = 2d/(2d-1)$ is the conjugate H\"older exponent. For the convolution, by Minkowski,
    \begin{align*}
        \norm{\Phi(t,\cdot) \ast \mu_0}_{L^{(2d)'}(B_M)} &= \norm{\int_{\R^d} \Phi(t,\cdot -y) \,d\mu_0(y)}_{L^{(2d)'}(\R^d)} \\
        &\leq \int_{\R^d} \norm{\Phi(t, \cdot -y)}_{L^{(2d)'}} \,d\mu_0(y) \\
        &= \norm{\Phi(t)}_{L^{(2d)'}}
    \end{align*}
    where the last line is due to translation invariance. By heat kernel bounds \cite{BV22},
    \begin{align*}
       \int_0^1 \norm{f_n(t)}_{L^{2d}(B_M)} \norm{\Phi(t) \ast \mu_0}_{L^{(2d)'}(B_M)} \dt &\lesssim_d \int_0^1 t^{-1/4} \norm{f_n(t)}_{L^{2d}(B_M)} \dt \\
        &\lesssim \norm{f_n}_{L^2_t L^{2d}(B_M)} \\
        &\lesssim_{d,M} \norm{u_n -u}_{L^2_t H^{s+1}(B_M)}
    \end{align*}
    which tends to zero. The final line above is due to Sobolev embedding. Equivalence of $P$ gives the convergence under $R$ as well.

    In total, all terms in \eqref{eqn:A.1} converge uniformly in $R$-probability. Sending $M \to \infty$ in the stopping time gives the claim by continuity of sample paths.
\end{proof}

In Section~\ref{sec:4}, we work on $\T^d$ so all local statements above can be made globally. 
\\~\\
\noindent \textbf{Acknowledgements and AI Tools} The authors acknowledge financial support by NSF CAREER award DMS-2143861. The third author acknowledges financial support by AFOSR grant FA9550-23-1-0324. We also thank the Princeton Department of Operations Research and Financial Engineering for access to AI resources. GPT models were used for editorial assistance, literature searches, and the development of some arguments. All facets of the proofs were rigorously checked and fully rewritten by the authors.

\newpage
\printbibliography

@article{A66,
  author    = {Arnold, Vladimir},
  journal   = {Annales de l'institut Fourier},
  language  = {fre},
  number    = {1},
  pages     = {319-361},
  publisher = {Association des Annales de l'Institut Fourier},
  title     = {Sur la géométrie différentielle des groupes de Lie de dimension infinie et ses applications à l'hydrodynamique des fluides parfaits},
  url       = {http://eudml.org/doc/73896},
  volume    = {16},
  year      = {1966}
}

@article{ACLZ20,
  author    = {Marc Arnaudon and Ana Bela Cruzeiro and Christian L{\'e}onard and Jean-Claude Zambrini},
  title     = {{An entropic interpolation problem for incompressible viscous fluids}},
  volume    = {56},
  journal   = {Annales de l'Institut Henri Poincaré, Probabilités et Statistiques},
  number    = {3},
  publisher = {Institut Henri Poincaré},
  pages     = {2211 -- 2235},
  year      = {2020},
  doi       = {10.1214/19-AIHP1036},
  url       = {https://doi.org/10.1214/19-AIHP1036}
}

@article{B20,
  author  = {Baradat, Aymeric},
  title   = {On the Existence of a Scalar Pressure Field in the Brödinger Problem},
  journal = {SIAM Journal on Mathematical Analysis},
  volume  = {52},
  number  = {1},
  pages   = {370-401},
  year    = {2020},
  doi     = {10.1137/19M127700X},
  url     = {https://doi.org/10.1137/19M127700X}
}

@article{B89,
  title   = {The least action principle and the related concept of generalized flows for incompressible perfect fluids},
  author  = {Brenier, Yann},
  journal = {Journal of the American Mathematical Society},
  volume  = {2},
  number  = {2},
  pages   = {225--255},
  year    = {1989}
}

@article{BL20,
  title   = {Minimizing relative entropy of path measures under marginal constraints},
  author  = {Baradat, Aymeric and L{\'e}onard, Christian},
  journal = {arXiv preprint arXiv:2001.10920},
  year    = {2020}
}

@misc{BMH26,
  title         = {Learning {{Generative Dynamics}} with {{Soft Law Constraints}}: {{A McKean-Vlasov FBSDE Approach}}},
  shorttitle    = {Learning {{Generative Dynamics}} with {{Soft Law Constraints}}},
  author        = {Boustany, Samer El and Mekkaoui, Samy and Hafsi, Yadh and Alouadi, Alexandre and Pham, Huy{\^e}n},
  year          = 2026,
  month         = may,
  number        = {arXiv:2605.08928},
  eprint        = {2605.08928},
  primaryclass  = {math.OC},
  publisher     = {arXiv},
  doi           = {10.48550/arXiv.2605.08928},
  archiveprefix = {arXiv}
}

@article{BTH21,
  title   = {Diffusion schr\"odinger bridge with applications to score-based generative modeling},
  author  = {De Bortoli, Valentin and Thornton, James and Heng, Jeremy and Doucet, Arnaud},
  journal = {Advances in neural information processing systems},
  volume  = {34},
  pages   = {17695--17709},
  year    = {2021}
}

@inproceedings{Fo88,
  author    = {F{\"o}llmer, Hans},
  editor    = {Hennequin, Paul-Louis},
  title     = {Random fields and diffusion processes},
  booktitle = {{\'E}cole d'{\'E}t{\'e} de Probabilit{\'e}s de Saint-Flour XV--XVII, 1985--87},
  year      = {1988},
  publisher = {Springer Berlin Heidelberg},
  address   = {Berlin, Heidelberg},
  pages     = {101--203},
  isbn      = {978-3-540-46042-8}
}

@book{KS91,
  title     = {Brownian Motion and Stochastic Calculus},
  author    = {Karatzas, I. and Shreve, S.},
  isbn      = {9780387976556},
  lccn      = {96167783},
  series    = {Graduate Texts in Mathematics (113) (Book 113)},
  year      = {1991},
  publisher = {Springer New York}
}

@article{L01,
  title        = {Minimization of Energy Functionals Applied to Some Inverse Problems},
  author       = {L{\'e}onard, Christian},
  date         = {2001-01-01},
  journaltitle = {Applied Mathematics \& Optimization},
  shortjournal = {Appl Math Optim},
  volume       = {44},
  number       = {3},
  pages        = {273--297},
  issn         = {1432-0606},
  doi          = {10.1007/s00245-001-0019-5},
  url          = {https://doi.org/10.1007/s00245-001-0019-5}
}

@inbook{L12,
  author    = {L{\'e}onard, Christian},
  editor    = {Donati-Martin, Catherine
               and Lejay, Antoine
               and Rouault, Alain},
  title     = {Girsanov Theory Under a Finite Entropy Condition},
  booktitle = {S{\'e}minaire de Probabilit{\'e}s XLIV},
  year      = {2012},
  publisher = {Springer Berlin Heidelberg},
  address   = {Berlin, Heidelberg},
  pages     = {429--465},
  isbn      = {978-3-642-27461-9},
  doi       = {10.1007/978-3-642-27461-9_20},
  url       = {https://doi.org/10.1007/978-3-642-27461-9_20}
}

@article{L14,
  title   = {A survey of the Schrödinger problem and some of its  connections with optimal transport},
  journal = {Discrete and Continuous Dynamical Systems},
  volume  = {34},
  number  = {4},
  pages   = {1533-1574},
  year    = {2014},
  issn    = {1078-0947},
  doi     = {10.3934/dcds.2014.34.1533},
  url     = {https://www.aimsciences.org/article/id/d5bcf817-901d-4104-b7da-eade7847c53e},
  author  = {Christian Léonard}
}

@misc{M21,
  url    = {https://abdulwahabshashi.github.io/Website/Master_thesis_Abdulwahab_Mohamed.pdf},
  title  = {Schrodinger Bridges with Multimarginal Constraints: Master Thesis},
  author = {Mohamed, Abdulwahab},
  year   = {2021}
}

@article{MTX25,
  title   = {Schr\"odinger bridge for generative AI: Soft-constrained formulation and convergence analysis},
  author  = {Ma, Jin and Tan, Ying and Xu, Renyuan},
  journal = {arXiv preprint arXiv:2510.11829},
  year    = {2025}
}

@misc{N21,
  title   = {Introduction to entropic optimal transport},
  author  = {Nutz, Marcel},
  journal = {Lecture notes, Columbia University},
  year    = {2022}
}

@article{YKS25,
  title     = {Convergence rate of the solution of multi-marginal Schr{\"o}dinger bridge problem with marginal constraints from SDEs},
  author    = {Yao, Rentian and Kim, Young-Heon and Schiebinger, Geoffrey},
  journal   = {Electronic Communications in Probability},
  volume    = {30},
  pages     = {1--12},
  year      = {2025},
  publisher = {The Institute of Mathematical Statistics and the Bernoulli Society}
}

@misc{BF20,
  title = {Generalized Entropy Minimization under Full Marginal Constraints},
  author = {{Backhoff-Veraguas}, Julio and Fontbona, Joaqu{\'i}n},
  year = 2020,
  month = apr,
  number = {arXiv:2004.10679},
  doi = {10.48550/arXiv.2004.10679},
}

@book{T23,
  title = {Partial {{Differential Equations I}}: {{Basic Theory}}},
  shorttitle = {Partial {{Differential Equations I}}},
  author = {Taylor, Michael E.},
  year = 2023,
  series = {Applied {{Mathematical Sciences}}},
  volume = {115},
  publisher = {Springer International Publishing},
  address = {Cham},
  doi = {10.1007/978-3-031-33859-5},
  isbn = {978-3-031-33858-8},
}

@article{AK18,
  title = {Mapping Theorems for {{Sobolev}} Spaces of Vector-Valued Functions},
  author = {Arendt, Wolfgang and Kreuter, Marcel},
  date = {2018},
  journaltitle = {Studia Mathematica},
  shortjournal = {Stud. Math.},
  volume = {240},
  number = {3},
  pages = {275--299},
  issn = {0039-3223, 1730-6337},
  doi = {10.4064/sm8757-4-2017},
}

@article{CM09,
  title = {Parabolic Systems with Coupled Boundary Conditions},
  author = {Cardanobile, Stefano and Mugnolo, Delio},
  date = {2009-08},
  journaltitle = {Journal of Differential Equations},
  shortjournal = {J. Differ. Equ.},
  volume = {247},
  number = {4},
  pages = {1229--1248},
  issn = {00220396},
  doi = {10.1016/j.jde.2009.04.013},
}

@article{CL20,
  title = {A {{Differential Approach}} to the {{Multi-Marginal Schrödinger System}}},
  author = {Carlier, Guillaume and Laborde, Maxime},
  date = {2020-01},
  journaltitle = {SIAM Journal on Mathematical Analysis},
  shortjournal = {SIAM J. Math. Anal.},
  volume = {52},
  number = {1},
  pages = {709--717},
  issn = {0036-1410, 1095-7154},
  doi = {10.1137/19M1253800},
}

@article{DMG20,
  title = {An {{Optimal Transport Approach}} for the {{Schrödinger Bridge Problem}} and {{Convergence}} of {{Sinkhorn Algorithm}}},
  author = {Di Marino, Simone and Gerolin, Augusto},
  date = {2020-11},
  journaltitle = {Journal of Scientific Computing},
  shortjournal = {J. Sci. Comput.},
  volume = {85},
  number = {2},
  pages = {27},
  issn = {0885-7474, 1573-7691},
  doi = {10.1007/s10915-020-01325-7},
}

@article{CL94,
  author = {Cattiaux, Patrick and Léonard, Christian},
  journal = {Annales de l'I.H.P. Probabilités et statistiques},
  number = {1},
  pages = {83-132},
  publisher = {Gauthier-Villars},
  title = {Minimization of the Kullback information of diffusion processes},
  url = {http://eudml.org/doc/77476},
  volume = {30},
  year = {1994},
}

@article{M06,
  title = {Semimartingales from the {{Fokker-Planck Equation}}},
  author = {Mikami, Toshio},
  date = {2006-03},
  journaltitle = {Applied Mathematics and Optimization},
  shortjournal = {Appl. Math. Optim.},
  volume = {53},
  number = {2},
  pages = {209--219},
  issn = {0095-4616, 1432-0606},
  doi = {10.1007/s00245-005-0844-z},
  url = {https://link.springer.com/10.1007/s00245-005-0844-z},
}

@article{Mi21,
  title = {Stochastic Optimal Transport Revisited},
  author = {Mikami, Toshio},
  date = {2021-02},
  journaltitle = {SN Partial Differential Equations and Applications},
  shortjournal = {SN Partial Differ. Equ. Appl.},
  volume = {2},
  number = {1},
  pages = {5},
  issn = {2662-2963, 2662-2971},
  doi = {10.1007/s42985-020-00059-3},
  url = {http://link.springer.com/10.1007/s42985-020-00059-3},
}

@article{DG87,
  title = {Large Deviations from the Mckean-Vlasov Limit for Weakly Interacting Diffusions},
  author = {Dawsont, Donald A. and Gärtner, Jürgen},
  date = {1987-04},
  journaltitle = {Stochastics},
  volume = {20},
  number = {4},
  pages = {247--308},
  issn = {0090-9491},
  doi = {10.1080/17442508708833446},
  url = {http://www.tandfonline.com/doi/abs/10.1080/17442508708833446},
}

@article{CL95,
  author = {Cattiaux, Patrick and Léonard, Christian},
  journal = {Forum mathematicum},
  number = {1},
  pages = {95-116},
  title = {Large deviations and Nelson processes.},
  url = {http://eudml.org/doc/186450},
  volume = {7},
  year = {1995},
}

@article{DP91,
  title = {A Stochastic Control Approach to Reciprocal Diffusion Processes},
  author = {Dai Pra, Paolo},
  date = {1991-01},
  journaltitle = {Applied Mathematics and Optimization},
  shortjournal = {Appl. Math. Optim.},
  volume = {23},
  number = {1},
  pages = {313--329},
  issn = {0095-4616, 1432-0606},
  doi = {10.1007/BF01442404},
  url = {http://link.springer.com/10.1007/BF01442404},
}

@book{BV22,
  title = {The {{Mathematical Analysis}} of the {{Incompressible Euler}} and {{Navier-Stokes Equations}}},
  author = {Bedrossian, Jacob and Vicol, Vlad},
  year = 2022,
  month = sep,
  series = {Graduate {{Studies}} in {{Mathematics}}},
  volume = {225},
  publisher = {American Mathematical Society},
  address = {Providence, Rhode Island},
  doi = {10.1090/gsm/225},
  isbn = {978-1-4704-7177-4 978-1-4704-7049-4 978-1-4704-7178-1 978-1-4704-7651-9},
  langid = {english}
}

@article{PNW21,
	author = {Pooladian, Aram-Alexandre and Niles-Weed, Jonathan},
	journal = {arXiv preprint arXiv:2109.12004},
	title = {Entropic estimation of optimal transport maps},
	year = {2021}
}

@misc{CCGT25,
      title={A semiconcavity approach to stability of entropic plans and exponential convergence of Sinkhorn's algorithm}, 
      author={Alberto Chiarini and Giovanni Conforti and Giacomo Greco and Luca Tamanini},
      year={2025},
      eprint={2412.09235},
      archivePrefix={arXiv},
      primaryClass={math.PR},
      url={https://arxiv.org/abs/2412.09235}, 
}

@article{M90,
  title = {Variational Processes from the Weak Forward Equation},
  author = {Mikami, Toshio},
  date = {1990-12},
  journaltitle = {Communications in Mathematical Physics},
  shortjournal = {Commun. Math. Phys.},
  volume = {135},
  number = {1},
  pages = {19--40},
  issn = {0010-3616, 1432-0916},
  doi = {10.1007/BF02097655},
  url = {http://link.springer.com/10.1007/BF02097655},
  langid = {english}
}

@online{MTXY26,
  title = {Soft-Constrained {{Schrödinger}} Bridge for Generative {{AI}}: Numerical Algorithms and Approximation Guarantees},
  shorttitle = {Soft-Constrained {{Schrödinger}} Bridge for Generative {{AI}}},
  author = {Ma, Jin and Tan, Ying and Xu, Renyuan and Yan, Qinxin},
  date = {2026-11-15},
  eprint = {2611.20312},
  eprinttype = {arXiv},
  eprintclass = {math.OC},
  doi = {10.48550/arXiv.2611.20312},
  url = {http://arxiv.org/abs/2611.20312},
}

@book{E22,
  title = {Partial {{Differential Equations}}},
  author = {Evans, Lawrence C.},
  date = {2022},
  series = {Graduate Studies in Mathematics},
  edition = {Second edition},
  number = {19},
  publisher = {American Mathematical Society},
  location = {Providence, Rhode Island},
  isbn = {978-1-4704-6942-9},
  langid = {english},
  pagetotal = {712},
}

@article{KR05,
  title = {Strong Solutions of Stochastic Equations with Singular Time Dependent Drift},
  author = {Krylov, N.V. and Röckner, M.},
  date = {2005-02},
  journaltitle = {Probability Theory and Related Fields},
  shortjournal = {Probab. Theory Relat. Fields},
  volume = {131},
  number = {2},
  pages = {154--196},
  issn = {0178-8051, 1432-2064},
  doi = {10.1007/s00440-004-0361-z},
  url = {https://link.springer.com/10.1007/s00440-004-0361-z},
}

@article{V81,
  title = {On Strong Solutions and Explicit Formulas for Solutions of Stochastic Integral Equations},
  author = {Veretennikov, A J},
  date = {1981-04-30},
  journaltitle = {Mathematics of the USSR-Sbornik},
  shortjournal = {Math. USSR-Sb.},
  volume = {39},
  number = {3},
  pages = {387--403},
  issn = {0025-5734},
  doi = {10.1070/SM1981v039n03ABEH001522},
  url = {https://www.mathnet.ru/eng/sm2601},
}
\end{document}